\documentclass[11pt, a4paper]{article}

\usepackage[UKenglish]{babel}
\usepackage[top=2.5cm, left=2.25cm, right=2.25cm, bottom = 2.5cm]{geometry}

\usepackage{setspace}
\usepackage{graphicx} 
\usepackage{mathtools}
\usepackage{amsmath,amssymb,amsthm, pdftexcmds, stmaryrd}
\usepackage{leftindex}

\usepackage[backend=biber, style=alphabetic]{biblatex}
\usepackage{csquotes}
\usepackage{enumerate}
\usepackage[shortlabels]{enumitem}[shortlabels]
\usepackage{array}
\usepackage{subcaption}
\usepackage{adjustbox}
\usepackage{tikz}
\usetikzlibrary{arrows.meta}
\usepackage{quiver}
\usepackage{hyperref}
\usepackage{caption}

\usepackage[framemethod=TikZ]{mdframed}

\theoremstyle{plain}
\newtheorem{innerthm}{Theorem}[section]
\newtheorem{innerprop}[innerthm]{Proposition}
\newtheorem{innerlemma}[innerthm]{Lemma}
\newtheorem{innercor}[innerthm]{Corollary}

\theoremstyle{definition}
\newtheorem{innerdef}[innerthm]{Definition}
\newtheorem{innerex}[innerthm]{Example}
\newtheorem{innerrem}[innerthm]{Remark}

\newenvironment{theorem}
  {\begin{mdframed}[linecolor=black,linewidth=1pt]\begin{innerthm}}
  {\end{innerthm}\end{mdframed}}

  \newenvironment{proposition}
  {\begin{mdframed}[linecolor=black,linewidth=1pt]\begin{innerprop}}
  {\end{innerprop}\end{mdframed}}

\newenvironment{lemma}
  {\begin{mdframed}[linecolor=black,linewidth=1pt]\begin{innerlemma}}
  {\end{innerlemma}\end{mdframed}}
  
\newenvironment{corollary}
  {\begin{mdframed}[linecolor=black,linewidth=1pt]\begin{innercor}}
  {\end{innercor}\end{mdframed}}

\newenvironment{definition}
  {\begin{mdframed}[linecolor=black,linewidth=1pt]\begin{innerdef}}
  {\end{innerdef}\end{mdframed}}

\newenvironment{example}
  {\begin{mdframed}[linecolor=black,linewidth=1pt]\begin{innerex}}
  {\end{innerex}\end{mdframed}}

\newcommand{\imgheight}{0.38\textwidth}
\newcommand{\colsep}{0.04\textwidth}
\newcommand{\rowsep}{0.5em}

\newcommand{\diagram}[1]{%
    \adjustbox{max height=\imgheight}{%
        \includegraphics{#1}%
    }%
}

\newcommand{\blank}{\underline{\,\,}}

\newcommand{\Cat}{\mathsf{Cat}}
\newcommand{\Set}{\mathsf{Set}}
\newcommand{\Rel}{\mathsf{Rel}}
\newcommand{\FinSet}{\mathsf{FinSet}}
\newcommand{\Dbl}{\mathsf{Dbl}}

\newcommand{\R}{\mathbb{R}}

\newcommand{\src}{\mathsf{dom}}
\newcommand{\tgt}{\mathsf{cod}}

\newcommand{\Hom}{\operatorname{Hom}}

\newcommand{\op}{\operatorname{op}}

\newcommand{\CoE}{\operatorname{CoE}}
\newcommand{\TSCoE}{\operatorname{TSCoE}}
\newcommand{\Diag}{\operatorname{\Delta CoE}}
\newcommand{\DDiag}{\operatorname{\Delta \mathbb{C}oE}}
\newcommand{\TSDCoE}{\operatorname{TS\mathbb{C}oE}}
\newcommand{\Fib}{\operatorname{Fib}}
\newcommand{\DFib}{\operatorname{DFib}}
\newcommand{\DDFib}{\operatorname{D\mathbb{F}ib}}
\newcommand{\TSDFib}{\operatorname{TSDFib}}
\newcommand{\TSDDFib}{\operatorname{TSD\mathbb{F}ib}}
\newcommand{\apex}{\operatorname{apex}}
\newcommand{\lft}{\operatorname{leftfoot}}
\newcommand{\rft}{\operatorname{rightfoot}}

\newcommand{\A}{\mathbb{A}}
\newcommand{\B}{\mathbb{B}}
\newcommand{\D}{\mathbb{D}}
\newcommand{\E}{\mathbb{E}}
\newcommand{\K}{\mathbb{K}}
\newcommand{\X}{\mathbb{X}}

\newcommand{\I}{\mathsf{id}}
\newcommand{\SSpan}{\mathsf{\mathbb{S}pan}}
\newcommand{\Span}{\mathsf{Span}}
\newcommand{\Spanop}{\operatorname{Span}}
\newcommand{\CCospan}{\mathsf{\mathbb{C}ospan}}
\newcommand{\Cospan}{\mathsf{Cospan}}
\newcommand{\CCospanWPB}{\mathsf{\mathbb{C}ospan_{wpb}}}
\newcommand{\CCospanPB}{\mathsf{\mathbb{C}ospan_{pb}}}
\newcommand{\FinCCospanPB}{\mathsf{\mathbb{F}inCospan_{pb}}}
\newcommand{\FinCospanPB}{\mathsf{FinCospan_{pb}}}
\newcommand{\CospanWPB}{\mathsf{Cospan_{wpb}}}
\newcommand{\Rep}{\mathsf{\mathbb{R}ep}}

\newcommand{\Ccal}{\mathcal{C}}

\newcommand{\Acal}{\mathcal{A}}
\newcommand{\Bcal}{\mathcal{B}}

\newcommand{\Kcal}{\mathcal{K}}

\usepackage{mathrsfs}
\newcommand{\Pscr}{\mathscr{P}}

\newcommand{\Sys}[1]{\operatorname{{#1}-Sys}}

\newcommand{\SSys}{\operatorname{\mathbb{S}ys}}

\newcommand{\nNet}{\operatorname{\mathbb{N}et}}

\newcommand{\assoc}{\mathsf{assoc}}
\newcommand{\unitL}{\mathsf{lunit}}
\newcommand{\unitR}{\mathsf{runit}}

\def\proarrow{%
  \mathrel{%
    \longrightarrow\mathrel{\mathrlap{\mkern-18mu\raisebox{0.1ex}{$\shortmid$}}}%
  }%
}

\def\xproarrow#1{%
  \mathrel{%
    \overset{#1}{\longrightarrow\mathrel{\mathrlap{\mkern-18mu\raisebox{0.1ex}{$\shortmid$}}}}%
  }%
}

\newcommand{\pullback}[2]{{}_{#1}\kern-\scriptspace{\times}_{#2}}

\title{The Two-sided Double Category of Elements and its Role in Constructing Double Categories of Decorated Cospans}
\usepackage{authblk}

\author[1]{Joe Pratt-Johns\thanks{Corresponding Author}}
\author[1]{Chris Guiver}
\author[2]{Peter Andras}

\affil[1]{Edinburgh Napier University}
\affil[2]{Abertay University}

\begin{document}
\maketitle
\begin{abstract}
    We generalise Par\'e's double category of elements by introducing the two-sided double category of elements, which takes as input a lax double functor from a product of double categories to the double category of sets and spans, and produces a span of double categories. When the feet of this span coincide, we define its diagonal double subcategory. We use these ideas to build on the observation of Patterson that double categories of decorated cospans arise as double Grothendieck constructions whose base double category has cospans as its proarrows. In particular, we are inspired by a recent paper of Motamed, Otter, and Roff to construct a double category of open social systems and their positional reductions. We also recover Baez and Courser's double category of dynamical systems and their coarse-grainings. We close by proving a representation theorem that uses the two-sided double category of elements construction to characterise appropriately-defined two-sided discrete double fibrations.
\end{abstract}



\tableofcontents
\section{Introduction}

Every presheaf~$\Omega : \Bcal^{\op} \to \Set$ has an associated category~$\CoE(\Omega) \to \Bcal$ called its \emph{category of elements}. It is well known that this construction is the left-to-right direction of an isomorphism of categories
\[\Cat(\Bcal^{\op},\Set) \cong \DFib(\Bcal) \hookrightarrow \Cat/\Bcal\]
where~$\DFib(\Bcal)$ is the full subcategory of~$\Cat/\Bcal$ containing only the so-called \emph{discrete fibrations}. 

The categorification of~$\CoE$ is known as the \emph{Grothendieck construction}, after Alexander Grothendieck~\cite{Groth}. It takes as input a (pseudo) functor~$\Omega : \Bcal^{\op} \to \Cat$ and lands in the full subcategory~$\Fib{\Bcal} \hookrightarrow \Cat/\Bcal$ of so-called \emph{Grothendieck fibrations}, or simply \emph{fibrations}.

Any profunctor~$\Omega : \Acal^{\op} \times \Bcal \to \Set$ has an associated category~$\Acal \leftarrow \TSCoE(\Omega) \rightarrow B$ called its \emph{two-sided category of elements}, whose definition we recall in Section~\ref{sec:TSCoE}. It is well known \cite[Theorem 2.3.2]{Riehl} that this construction is the left-to-right direction of an equivalence of categories
\[\Cat(\Acal^{\op} \times \Bcal,\Set) \simeq \TSDFib(\Acal,\Bcal) \hookrightarrow \Spanop(\Acal,\Bcal)\]
where~$\TSDFib(\Acal, \Bcal)$ is the full subcategory of~$\Spanop(\Acal,\Bcal)$ containing only the so-called \emph{two-sided discrete fibrations}. 
A concise summary of these facts is available in~\cite[Section 2]{Riehl}.

Par\'e~\cite[Section 3.7]{Pare} describes a double-categorical version of the category of elements which takes as input a lax double functor~$\B^{\op} \to \SSpan$, where~$\SSpan$ is a double category whose proarrows are spans of sets. Per Lambert~\cite[Theorem 2.4.3]{Lambert}, it is the left-to-right direction of an equivalence of categories
\begin{align}\label{eq:DCoE}
    \Dbl_{\text{lax}}(\B^{\op},\SSpan) \simeq \DDFib(\B)\,.
\end{align}
Here~$\Dbl_{\text{lax}}$ is the 2-category of double categories, lax double functors, and double transformations, and~$\DDFib(\B)$ is the category of so-called \emph{discrete double fibrations} over~$\B$. Discrete double fibrations are defined by Lambert to be category objects in the category of discrete fibrations. Subsequently, Cruttwell, Lambert, Pronk, and Szyld have given a corresponding account of double Grothendieck constructions and double (Grothendieck) fibrations~\cite{Crutt}. 

In Section~\ref{sec:TSDCoE} we describe a double-categorical version of the two-sided category of elements which takes as input a lax double functor~$\A^{\op} \times \B \to \SSpan$. We call it the \emph{two-sided double category of elements} and denote it by
\[\TSDCoE : \Dbl_{\text{lax}}(\A^{\op} \times \B, \SSpan) \to \Spanop(\A,\B)\,.\]
We finish Section~\ref{sec:TSDCoE} by defining a functor
\[\DDiag : \Dbl_{\text{lax}}(\A^{\op} \times \A, \SSpan) \to \Dbl_{\text{str}}/\A\,,\]
which sends a lax double functor to what we call the \emph{diagonal double subcategory} of its two-sided double category of elements.

Meanwhile, systems of various flavours~\cite{open_elec,open_reac,open_stockflow} have been `opened up' using Fong's \cite{Fong} \emph{decorated cospan} approach, which is a framework for constructing (hypergraph) categories whose morphisms are open systems. Since many systems of interest also have a natural interpretation as the \emph{objects} of a category whose morphisms relate structure, it is natural to construct double categories whose proarrows are certain decorated cospans and whose cells are certain structure-relating morphisms. For example, Baez and Master~\cite{Master_open_Petri} construct double categories of open Petri nets whose cells are certain morphisms of Petri nets. 

Patterson~\cite{Patt} has since reproduced and generalised many such constructions using the double Grothendieck construction; they define the \emph{double category of~$F$-decorated cospans} for a lax double functor~$F : \CCospan \to \SSpan(\Cat)$ to be the double Grothendieck construction~$\int F$. The motivating observation for Section~\ref{sec:apps} is that there are reasonable and useful `double categories of decorated cospans' that are not recovered by Patterson's definition but which can be constructed using~$\DDiag$. 

We give a novel example involving social systems, and we also recover an example existing in the literature. The example already present in the literature is Baez and Courser's~\cite{Courser} double category of open Markov processes and their coarse-grainings. Recent work by Motamed, Otter, and Roff~\cite{motamed26} inspires our novel example, where we construct a double category of cospans decorated by \emph{social systems} ($n$-coloured graphs) whose cells are certain \emph{positional reductions}. We find it instructive that these two constructions `rhyme', and we contend that the two-sided double category of elements framing is valuable to the extent that it emphasises this.

In Section~\ref{sec:rep_thm}, we define \emph{two-sided discrete double fibrations} as two-sided discrete fibrations internal to the 2-category of double categories, strict double functors, and double transformations. This is per Street's representational definition of two-sided discrete fibration internal to a 2-category, which we learned from~\cite[Definition 3.2.1]{Riehl}. In Proposition~\ref{prop:TSDDF}, we show that such objects are more easily characterised as spans of double categories whose object/arrow and proarrow/cell components are ordinary two-sided discrete fibrations. We then follow the template of Lambert's representation theorem~(\ref{eq:DCoE}) to prove Theorem~\ref{thm:rep2}, which establishes an equivalence of categories
\[\Dbl_{\text{lax}}(\A^{\op} \times \B,\SSpan) \simeq \TSDDFib(\A,\B)\,,\]
the left-to-right direction of which is~$\TSDCoE$. 

In summary, our paper presents one novel theoretical result and one novel idea for applications. The theoretical result is Theorem~\ref{thm:rep2}, which is a `two-sided' extension of Lambert's \cite[Theorem 2.4.3]{Lambert}. The idea for applications, which is a `two-sided' extension of Patterson's characterisation of double categories of decorated cospans, is illustrated by the two examples in Section~\ref{sec:apps}.

The number of different sorts of entities that we need variables for in the paper presents a challenge when it comes to naming conventions. Wherever possible, the font of a variable will follow these rules:
\begin{itemize}
    \item uppercase Roman for objects of categories, objects of double categories, and proarrows;
    \item lowercase Roman for morphisms, arrows, and cells;
    \item calligraphic for categories;
    \item blackboard bold for double categories;
    \item uppercase Greek for functors and double functors;
    \item lowercase Greek for natural transformations and double transformations.
\end{itemize}
Specific categories, like~$\Cat$ and~$\Set$, are written in sans-serif font. Specific double categories, like~$\SSpan$ and~$\CCospan$, are written in sans-serif font with a blackboard bold first letter.

\section{The two-sided double category of elements}
In this section, we recall both the two-sided category of elements construction and also the double category theory required for the rest of the paper. We then present the two-sided double category of elements and define its diagonal double subcategory. 

\subsection{The two-sided category of elements}\label{sec:TSCoE}
Recall that for a pair of categories~$\Acal$ and~$\Bcal$ there is a category~$\Spanop(\Acal,\Bcal)$ whose objects are spans~$\Acal \leftarrow \bullet \rightarrow \Bcal$ and whose morphisms are functors between the apexes such that the obvious triangles commute. From a profunctor~$\Omega : \Acal^{\op} \times \Bcal \to \Set$ we obtain an object of~$\Spanop(\Acal,\Bcal)$ via the \emph{two-sided category of elements} construction, which is in fact the object component of a functor 
\[\TSCoE : \Cat(\Acal^{\op} \times \Bcal, \Set) \to \Spanop(\Acal,\Bcal)\,.\] 

\begin{definition}
    The \emph{two-sided category of elements} associated with a profunctor 
    \[\Omega : \Acal^{\op} \times \Bcal \to \Set\] 
    is denoted~$\TSCoE(\Omega)$. It has:
    \begin{itemize}
        \item triples~$(A, K, B)$ as objects, where~$A$ and~$B$ are objects of~$\Acal$ and~$\Bcal$ respectively, and~$K$ is an element of~$\Omega(A,B)$; and
        \item pairs~$(a,b)$ as morphisms~$(A,K,B) \to (A',K',B')$, where~$a : A \to A'$ and~$b : B \to B'$ are morphisms of~$\Acal$ and~$\Bcal$ respectively, and~$\Omega(1_A,b)(K) = \Omega(a,1_{B'})(K')$.
    \end{itemize}
    Composition is component-wise in~$\Acal$ and~$\Bcal$ and the identity on~$(A,K,B)$ is~$(1_A,1_B)$. There are obvious projections 
    \[\Acal \xleftarrow{\pi_{\Acal}} \TSCoE(\Omega) \xrightarrow{\pi_{\Bcal}} \Bcal\,.\]
    Given a natural transformation 
    \[\omega : \Omega \Rightarrow \Omega' : \Acal^{\op} \times \Bcal \to \Set\,,\] 
    the functor~$\TSCoE(\omega) : \TSCoE(\Omega) \to \TSCoE(\Omega')$ acts on objects by 
    \[(A,K,B) \mapsto (A,\omega_{(A,B)}(K), B)\] 
    and on morphisms by~$(a,b) \mapsto (a,b)$.
\end{definition}

The above specialises to the standard category of elements construction when~$\Bcal$ is the terminal category.

When~$\Acal = \Bcal$, we denote by~$\Diag(\Omega) \to \TSCoE(\Omega)$ the equaliser of the projections
\begin{center}
\begin{tikzcd} \TSCoE(\Omega) \ar[r,shift left,"\pi_{\Acal}"] \ar[r,shift right,"\pi_{\Bcal}"'] & \Acal \,, \end{tikzcd}
\end{center}
which we call the \emph{diagonal category} associated to~$\Omega$. Explicitly, it has:
\begin{itemize}
    \item pairs~$(A,K)$ as objects, where~$K \in \Omega(A,A)$; and
    \item morphisms~$a : A \to A'$ as morphisms~$(A,K) \to (A',K')$, where~$\Omega(1_A,a)(K) = \Omega(a,1_{A'})(K')$.
\end{itemize}

Given a natural transformation 
\[\omega : \Omega \Rightarrow \Omega' : \Acal^{\op} \times \Acal \to \Set\,,\] 
the functor~$\Diag(\omega) : \Diag(\Omega) \to \Diag(\Omega')$ afforded by the universal property of the equaliser acts on objects by~$(A,K) \mapsto (A,\omega_{(A,A)}K)$
and on morphisms by~$a \mapsto a$. Putting these constructions together, we have a functor
\[\Diag : \Cat(\Acal^{\op} \times \Acal, \Set) \to \Cat/\Acal\,.\]

\begin{example}\label{ex:TSCoE}
    Given a locally small category~$\Acal$, the category~$\TSCoE(\Hom_\Acal)$ is the familiar arrow category~$\Acal^{\to}$. The category~$\Diag(\Hom_{\Acal})$ is the category of endomorphisms~$\Acal^{\circlearrowleft}$.

    Given a functor~$T : \Acal \to \Ccal$ with~$\Ccal$ locally small, consider the functor 
    \[\Sys{T} := \Hom_\Ccal(T(\blank), T(\blank)) : \Acal^{\op} \times \Acal \to \Set.\] 
    The category~$\Diag(\Sys{T})$ has pairs~$(A,v)$ as objects where~$A$ is an object of~$\Acal$ and~$v : T(A) \to T(A)$ is a morphism of~$\Ccal$. A morphism~$(A,v) \to (A',v')$ in~$\Diag(\Sys{T})$ is a morphism~$a : A \to A'$ in~$\Acal$ such that the square
    \[\begin{tikzcd}
    	{T(A)} & {T(A)} \\
    	{T(A')} & {T(A')}
    	\arrow["v", from=1-1, to=1-2]
    	\arrow["{T(a)}"', from=1-1, to=2-1]
    	\arrow["{T(a)}", from=1-2, to=2-2]
    	\arrow["{v'}"', from=2-1, to=2-2]
    \end{tikzcd}\]
    commutes.
\end{example}

\subsection{Double categories, double functors, and double transformations}
In this section, we recall several definitions and anchor the terminology and notation relating to double categories, double functors, and double transformations. There are many possible approaches to such an exposition, and the language and techniques used in the rest of the paper depend heavily on the choices we make here. Therefore, a reader who is familiar with double category theory may still wish to read this section. 

Here and for the remainder of the paper, we write~$\cdot$ for the horizontal composition of natural transformations in the 2-category~$\Cat$. When either participant in such a composition is just a functor, we mean to identify said functor with its identity natural transformation; the resulting operation~$\cdot$ in this case is sometimes called `whiskering'.

Tersely, a \emph{double category} is a pseudo category internal to~$\Cat$, as per~\cite[Section 1]{Ferr}. Explicitly, it is a tuple
\[\D = (\D^0, \D^1,\src,\tgt,\odot,\I,\assoc,\unitL,\unitR)\]
where 
\begin{itemize}
    \item~$\D^0$ is a category (the `category of objects and arrows');
    \item~$\D^1$ is a category (the `category of proarrows and cells');
    \item~$\src$ and~$\tgt$ are functors~$\D^1 \to \D^0$ (the `external domain' and `external codomain' functors respectively);
    \item~$\odot$ is a functor~$\D^1 \pullback{\tgt}{\src} \D^1 \to \D^1$ (the `external composition functor');
    \item~$\I$ is a functor~$\D^0 \to \D^1$ (the `external identities functor');
    \item~$\assoc$ is a natural isomorphism 
    \[\begin{tikzcd}
	{\D_1 \times_{\D_0} \D_1 \times_{\D_0} \D_1} && \D_1 \times_{\D_0} \D_1 \\
	\\
	{\D_1 \times_{\D_0} \D_1} && {\D_1}
	\arrow["{\odot \times 1}", from=1-1, to=1-3]
	\arrow[""{name=0, anchor=center, inner sep=0}, "{1\times \odot}"', from=1-1, to=3-1]
	\arrow[""{name=1, anchor=center, inner sep=0}, "\odot", from=1-3, to=3-3]
	\arrow["\odot"', from=3-1, to=3-3]
	\arrow[between={0.4}{0.6}, Rightarrow, nfold, from=0, to=1]
    \end{tikzcd}\] 
    (the `associator'); and
    \item~$\unitL$ is a natural isomorphism
    \[\begin{tikzcd}
    	{\D_1} & {} \\
    	\\
    	{\D_1\times_{\D_0}\D_1} & \D_1
    	\arrow[""{name=0, anchor=center, inner sep=0}, "{\langle\I,1\rangle}"', from=1-1, to=3-1]
    	\arrow["1", curve={height=-18pt}, from=1-1, to=3-2]
    	\arrow[""{name=1, anchor=center, inner sep=0}, draw=none, from=1-2, to=3-2]
    	\arrow["\odot"', from=3-1, to=3-2]
    	\arrow[shift right=2, between={0.3}{0.6}, Rightarrow, nfold, from=0, to=1]
    \end{tikzcd}\] 
    and~$\unitR$ is a natural isomorphism 
    \[\begin{tikzcd}
    	{\D_1} & {} \\
    	\\
    	{\D_1\times_{\D_0}\D_1} & \D_1
    	\arrow[""{name=0, anchor=center, inner sep=0}, "{\langle 1,\I\rangle}"', from=1-1, to=3-1]
    	\arrow["1", curve={height=-18pt}, from=1-1, to=3-2]
    	\arrow[""{name=1, anchor=center, inner sep=0}, draw=none, from=1-2, to=3-2]
    	\arrow["\odot"', from=3-1, to=3-2]
    	\arrow[shift right=2, between={0.3}{0.6}, Rightarrow, nfold, from=0, to=1]
    \end{tikzcd}\]
    (the `left unitor' and `right unitor' respectively).
\end{itemize}
These data are required to satisfy several conditions, which we summarise as:
\begin{itemize}
    \item the external signature of an external identity is as expected;
    \item the external signature of an external composite is as expected;
    \item the component cells of~$\assoc$,~$\unitR$, and~$\unitL$ are \emph{globular}, meaning their external domains and codomains are identities;
    \item~$\unitL \cdot \I = \unitR \cdot \I$;
    \item a triangle identity holds for~$\unitR$ and~$\unitL$;
    \item a pentagon identity holds for~$\assoc$. 
\end{itemize}
We refer to~\cite{Ferr} for the full details of these conditions. 

We write~$d : D \to D'$ to communicate the internal signature of an arrow~$d$ (a morphism of~$\D^0$). We write~$P : D \proarrow E$ to communicate the external signature of a proarrow~$P$ (an object of~$\D^1$). This means that~$\src(P) = D$  and~$\tgt(P) = E$. We write~$p : P \Rightarrow P'$ to communicate the internal signature of a cell~$p$ (a morphism of~$\D^1$), and we write
    \[\begin{tikzcd}
    	{D} & {E} \\
    	{D'} & {E'}
    	\arrow[""{name=0, anchor=center, inner sep=0}, "P"{inner sep=.8ex}, "\shortmid"{marking}, from=1-1, to=1-2]
    	\arrow["{d}"', from=1-1, to=2-1]
    	\arrow["{e}", from=1-2, to=2-2]
    	\arrow[""{name=1, anchor=center, inner sep=0}, "{P'}"'{inner sep=.8ex}, "\shortmid"{marking}, from=2-1, to=2-2]
    	\arrow["p", between={0.3}{0.7}, Rightarrow, nfold, from=0, to=1]
    \end{tikzcd}\]
to communicate, in addition, its external signature. This means that~$\src(p) = d$ and~$\tgt(p) = e$.

The above arrow directions are arranged so that the external composition of proarrows and cells is written with~$(\blank \odot \blank)$ in diagrammatic order. All internal compositions are written with~$\circ$ in traditional composition order.

\begin{example}
    The double category~$\SSpan$ is important for our purposes. It is defined as follows:
\begin{itemize}
    \item Objects are sets and arrows are functions.
    \item Proarrows~$A \proarrow B$ are spans of sets~$A \leftarrow X \to B$.
    \item Cells
            \[\begin{tikzcd}
            	A && B \\
            	{A'} && {B'}
            	\arrow[""{name=0, anchor=center, inner sep=0}, "{(A \leftarrow X \to B)}"{inner sep=.8ex}, "\shortmid"{marking}, from=1-1, to=1-3]
            	\arrow["a"', from=1-1, to=2-1]
            	\arrow["b", from=1-3, to=2-3]
            	\arrow[""{name=1, anchor=center, inner sep=0}, "{(A' \leftarrow X' \to B')}"'{inner sep=.8ex}, "\shortmid"{marking}, from=2-1, to=2-3]
            	\arrow[between={0.3}{0.7}, Rightarrow, nfold, from=0, to=1]
            \end{tikzcd}\]
        are commuting diagrams
        \[\begin{tikzcd}
        	A & X & B \\
        	{A'} & {X'} & {B'}
        	\arrow["a"', from=1-1, to=2-1]
        	\arrow[from=1-2, to=1-1]
        	\arrow[from=1-2, to=1-3]
        	\arrow["x", from=1-2, to=2-2]
        	\arrow["b", from=1-3, to=2-3]
        	\arrow[from=2-2, to=2-1]
        	\arrow[from=2-2, to=2-3]
        \end{tikzcd}\,.\]
    \item External composition is defined via pullback, so that 
    \[(A \leftarrow X \rightarrow B) \odot (B \leftarrow Y \rightarrow C) = (A \leftarrow X \leftarrow X \times_B Y \to Y \to C)\,.\]
    \item The external identity cell at an arrow~$a : A \to A'$ is
    \[\begin{tikzcd}
    	A & A & A \\
    	{A'} & {A'} & {A'}
    	\arrow[no head, from=1-1, to=1-2]
    	\arrow[shift left, no head, from=1-1, to=1-2]
    	\arrow["a"', from=1-1, to=2-1]
    	\arrow[no head, from=1-2, to=1-3]
    	\arrow[shift left, no head, from=1-2, to=1-3]
    	\arrow["a", from=1-2, to=2-2]
    	\arrow["a", from=1-3, to=2-3]
    	\arrow[no head, from=2-1, to=2-2]
    	\arrow[shift left, no head, from=2-1, to=2-2]
    	\arrow[no head, from=2-2, to=2-3]
    	\arrow[shift left, no head, from=2-2, to=2-3]
    \end{tikzcd}\,.\]
    \item Associators and unitors are formed from the obvious isomorphisms in~$\Set$.
\end{itemize}
By replacing spans with cospans, which compose via pushout, we obtain the double category~$\CCospan$.
\end{example}

We denote by~$\Span$ the category whose objects are spans of sets and whose morphisms are triples of morphisms between both legs and the apex making the obvious diagram commute. Then~$\SSpan_0 = \Set$,~$\SSpan^1 = \Span$, and the external domain and codomain functors are the obvious projections. Similarly,~$\CCospan^0 = \Set$ and~$\CCospan^1 = \Cospan$.

Given a double category~$\D$, we denote by~$\D^{\op}$ the obvious double category obtained by reversing the arrows and cells (but \emph{not} the proarrows). So,~$(\D^{\op})^0 = (\D^0)^{\op}$ and~$(\D^{\op})^1 = (\D^1)^{\op}$. For double categories~$\D$ and~$\E$, the double category~$\D \times \E$ is defined so that~$(\D \times \E)^0 = \D^0 \times \E^0$ and~$(\D \times \E)^1 = \D^1 \times \D^1$, with all the remaining data derived from the component double categories in the obvious way.

There are at least three useful notions of \emph{double functor} between double categories: \emph{strict}, \emph{pseudo}, and \emph{lax}. The adjectives refer to the strength of external functoriality; for example, a lax double functor preserves external composition and identities only up to natural and coherent assignments of globular cells (cells whose external domain and codomain are identities). 

Tersely, a \emph{lax double functor}~$\Phi : \D \to \E$ is a lax functor internal to~$\Cat$, as per~\cite[Section 1]{Ferr}. In fact, we follow the more recent convention for the direction of~$\mu$ and~$\nu$ below, so that what we call a lax functor would be a \emph{colax} functor in the language of~\cite{Ferr}.

Explicitly, if
\begin{align*}
    \D &= (\D^0, \D^1, \src^\D, \tgt^\D, \odot^\D, \I^\D,\assoc^\D,\unitL^\D, \unitR^\D) \text{ and} \\
    \E &= (\E^0, \E^1, \src^\E, \tgt^\E, \odot^\E, \I^\E,\assoc^\E,\unitL^\E, \unitR^\E)
\end{align*}
are double categories, a lax double functor~$\Phi : \D \to \E$ is a tuple 
\[(\Phi^0,\Phi^1,\mu,\nu)\]
where~$\Phi^0 : \D^0 \to \E^0$ and~$\Phi^1 : \D^1 \to \E^1$ are functors, and
\[\begin{tikzcd}
	{\D^1 \times_{\D^0}\D^1} && {\E^1 \times_{\E^0} \E^1} \\
	\\
	{\D^1} && {\E^1}
	\arrow["{\Phi^1 \times \Phi^1}", from=1-1, to=1-3]
	\arrow[""{name=0, anchor=center, inner sep=0}, "{\odot^{\D}}"', from=1-1, to=3-1]
	\arrow[""{name=1, anchor=center, inner sep=0}, "{\odot^{\E}}", from=1-3, to=3-3]
	\arrow["{\Phi^1}"', from=3-1, to=3-3]
	\arrow["\mu"', between={0.4}{0.6}, Rightarrow, nfold, from=1, to=0]
\end{tikzcd}\quad \text{and} \quad
\begin{tikzcd}
	{\D^0} && {\E^0} \\
	\\
	{\D^1} && {\E^1}
	\arrow["{\Phi^0}", from=1-1, to=1-3]
	\arrow[""{name=0, anchor=center, inner sep=0}, "{\I^\D}"', from=1-1, to=3-1]
	\arrow[""{name=1, anchor=center, inner sep=0}, "{\I^\E}", from=1-3, to=3-3]
	\arrow["{\Phi^1}"', from=3-1, to=3-3]
	\arrow["\nu"', between={0.4}{0.6}, Rightarrow, nfold, from=1, to=0]
\end{tikzcd}\]
are natural transformations; we call their components the `laxity cells' and `unity cells' respectively. These data are required to satisfy several conditions, which we summarise below:
\begin{itemize}
    \item We have~$\src \circ \Phi^1 = \Phi^0 \circ \src$, and~$\tgt \circ \Phi^1 = \Phi^0 \circ \tgt$. We refer to this as `compatibility with external domain and codomain.'
    \item The component cells of~$\mu$ (the `laxity' cells) and~$\nu$ (the `unity' cells) are globular.
    \item The following diagram in~$\Cat(\D^1 \times_{\D^0} \D^1 \times_{\D^0} \D^1)$ commutes:
\[\begin{tikzcd}[cramped, column sep=0em,row sep=2.25em]
	& {\odot^\E \circ (1\times \odot^\E) \circ (\Phi^1 \times \Phi^1 \times \Phi^1)} & \\
	{\odot^\E \circ (\Phi^1 \times \Phi^1) \circ (1 \times \odot^\D)} && {\odot^\E \circ (\odot^\E \times 1) \circ (\Phi^1 \times \Phi^1 \times \Phi^1)} \\
	\\
	{\Phi^1 \circ \odot^\D \circ (1 \times \odot^\D)} && {\odot^\E \circ (\Phi^1 \times \Phi^1) \circ (\odot^\D \times 1)} \\
	& {\Phi^1 \circ \odot^\D \circ (\odot^\D \times 1)}
	\arrow["{\odot^\E \cdot (\Phi^1 \times \mu)}"', from=1-2, to=2-1]
	\arrow["{\assoc^\E \cdot (\Phi^1 \times \Phi^1 \times \Phi^1)}", from=1-2, to=2-3]
	\arrow["{\mu \cdot (1 \times \odot^\D)}"', from=2-1, to=4-1]
	\arrow["{\odot^\E  \cdot (\mu \times \Phi^1) }", from=2-3, to=4-3]
	\arrow["{\Phi^1 \cdot \assoc^\D}"', from=4-1, to=5-2]
	\arrow["{\mu \cdot (\odot^\D \times 1)}", from=4-3, to=5-2]
\end{tikzcd}\,\,.\]
    We call this `associativity' for~$\mu$.
    \item The following diagrams in~$\Cat(\D^1, \E^1)$ commute:
\[\begin{tikzcd}
	{\odot^\E \circ \langle\I^\E \circ \src^\E,1\rangle \circ \Phi^1} && {\odot^\E \circ (\Phi^1 \times \Phi^1) \circ \langle \I^\D\circ \src, 1 \rangle} \\
	\\
	{\Phi^1} && {\Phi^1 \circ \odot^\D \circ \langle \I^\D \circ \src^\D, 1 \rangle}
	\arrow["{\odot^\E \cdot \langle \nu \cdot \src, \Phi^1\rangle}", from=1-1, to=1-3]
	\arrow["{\unitL^\E \cdot \Phi^1}"', from=1-1, to=3-1]
	\arrow["{\mu \cdot\langle \I^\D \circ \src^\D, 1 \rangle}", from=1-3, to=3-3]
	\arrow["{\Phi^1 \cdot \unitL^\D}", from=3-3, to=3-1]
\end{tikzcd}\]
\[\begin{tikzcd}
	{\odot^\E \circ \langle 1,\I^\E \tgt^\E\rangle \circ \Phi^1} && {\odot^\E \circ (\Phi^1 \times \Phi^1) \circ \langle 1,  \I^\D\circ \tgt \rangle} \\
	\\
	{\Phi^1} && {\Phi^1 \circ \odot^\D \circ \langle 1, \I^\D \circ \tgt^\D\rangle}
	\arrow["{\odot^\E \cdot \langle \Phi^1, \nu \cdot \tgt\rangle}", from=1-1, to=1-3]
	\arrow["{\unitR^\E \cdot \Phi^1}"', from=1-1, to=3-1]
	\arrow["{\mu \cdot\langle 1,  \I^\D \circ \tgt^\D \rangle}", from=1-3, to=3-3]
	\arrow["{\Phi^1 \cdot \unitR^\D}", from=3-3, to=3-1]
\end{tikzcd}\,\,.\]
    We call these `left and right unitivity for~$\nu$', respectively.
\end{itemize}

A strict double functor is a lax double functor whose laxity and unity cells are in fact identities. In this case, associativity for~$\mu$ reduces to the condition
\[\Phi^1 \cdot \assoc^\D = \assoc^\E \cdot (\Phi^1 \times \Phi^1 \times \Phi^1)\]
(`associators are preserved') and unitivity for~$\nu$ reduces to the conditions
\[\Phi^1 \cdot \unitL^\D = \unitL^\E \cdot \Phi^1 \quad \text{and} \quad \Phi^1 \cdot \unitR^\D = \unitR^\E \cdot \Phi^1\]
(`unitors are preserved').

We will call the appropriate notion of transformation between double functors for our purposes a \emph{double transformation}. Tersely, it is a natural transformation internal to~$\Cat$, as per~\cite[Section 3]{Ferr}. This means, given lax double functors~$\Phi, \Phi' : \D \to \E$ where
\[\Phi = (\Phi^0,\Phi^1,\mu,\nu) \quad \text{and} \quad
    \Phi' = (\Phi'^0,\Phi'^1,\mu',\nu')\,,\]
a double transformation~$\phi : \Phi \Rightarrow \Phi'$ is a tuple~$(\phi_0,\phi_1)$ where~$\phi^0 : \Phi^0 \Rightarrow \Phi'^0$ and~$\phi^1 : \Phi^1 \Rightarrow \Phi'^1$ are natural transformations. These data are required to satisfy several conditions, which we summarise below:
\begin{itemize}
    \item~$\src^\E \cdot \phi^1 = \phi^0 \cdot \src^\D$ and~$\tgt^\E \cdot \phi^1 = \phi^0 \cdot \tgt^\D$ as morphisms of the hom category~$\Cat(\D^1,\E^0)$. We refer to this as `compatibility with external domain and codomain,' and it can be understood as ensuring that~$\phi$ `builds well-typed cells.'
    \item~$(\phi^1 \cdot \odot^\D) \circ \mu  = \mu' \circ (\odot^\E \cdot (\phi^1 \times_{\phi_0} \phi^1))$
    as morphisms of~$\Cat(\D^1 \times_{\D_0} \D^1, \E^1)$, and
    \item~$(\phi^0\cdot \I) \circ \nu = \nu' \circ (\I\cdot \phi^0)$
    as morphisms of~$\Cat(\D^0,\E^1)$.  
\end{itemize} 
We refer to these last two conditions together as `functoriality for~$\phi$'; they are especially recognisable as `functoriality' when~$\Phi$ and~$\Phi'$ are strict. 

What we call a double transformation is called a \emph{vertical transformation} by some authors.

The composition of internal functors, as well as vertical and horizontal composition of internal transformations, is defined and checked in~\cite{Ferr}. Suffice it to say that for double functors and double transformations they are all performed component-wise at the object/arrow and proarrow/cell levels, and that from the laxity and unity cells of composable lax double functors we can construct laxity and unity cells on the composite. We denote by~$\Dbl_{\text{lax}}$ the resulting 2-category of double categories, lax double functors, and double transformations. In this context, the notations~$(\blank)^0$ and~$(\blank)^1$ become strict 2-functors~$\Dbl_{\text{lax}} \to \Cat$. 

We denote by~$\Dbl_{\text{str}} \hookrightarrow \Dbl_{\text{lax}}$ the wide and locally full 2-subcategory whose morphisms are strict double functors.  Note that although the double functors in~$\Dbl_{\text{str}}$ are strict, the objects are still what some authors would call `pseudo' or `weak' double categories; `strictness' of double categories is orthogonal to `strictness' of double functors.

Finally, for a pair of double categories~$(\A,\B)$, we denote by~$\Spanop(\A,\B)$ the category of spans~$\A \leftarrow \bullet \to \B$ in~$\Dbl_{\text{str}}$, whose morphisms are strict double functors between the apexes that make the obvious triangles commute.  

\subsection{The two-sided double category of elements}\label{sec:TSDCoE}
We now describe a two-sided category of elements construction in the double category setting. For double categories~$\A$ and~$\B$, this will be a functor
\[\TSDCoE : \Dbl_{\text{lax}}(\A^{\op} \times \B, \SSpan) \to \Spanop(\A,\B).\]
Let us write~$\lft, \apex, \rft : \Span \to \Set$ for the functors projecting to the left foot, apex, and right foot, respectively. Then, for a lax double functor
\[\Omega = (\Omega^0, \Omega^1,\mu,\nu) : \A^{\op} \times \B \to \SSpan\,,\]
we have:
\begin{itemize}
    \item a natural transformation
    \[\sigma : \apex \circ \Omega^1 \Rightarrow \Omega^0\circ(\src \times \src) = \lft \circ \Omega^1\,,\] 
    where, for a proarrow~$P$ of~$\A$ and a proarrow~$Q$ of~$\B$, the component~$\sigma_{(P,Q)}$ is the left leg of~$\Omega^1(P,Q)$; and
    \item a natural transformation 
    \[\tau : \apex \circ \Omega^1 \Rightarrow \Omega^0 \circ (\tgt \times \tgt) = \rft \circ \Omega^1\,,\] where the component~$\tau_{(P,Q)}$ is the right leg of~$\Omega^1(P,Q)$.
\end{itemize}
Armed with this notation, we can proceed with the construction. To simplify the notation, we will not use subscripts when the signature of the component of a natural transformation is clear from the context.
\begin{proposition}[Action of~$\TSDCoE$ on objects]\label{prop:TSDCoE}
    For every lax double functor
    \[\Omega = (\Omega^0,\Omega^1,\mu,\nu) : \A^{\op} \times \B \to \SSpan\,,\]
    there is a double category~$\TSCoE(\Omega)$ called the \emph{two-sided double category of elements} associated to~$\Omega$, such that: 
    \begin{itemize}
        \item~$(\TSDCoE(\Omega))^0 = \TSCoE(\Omega^0)$.
        \item A proarrow~$(A,K,B) \proarrow (C,L,D)$ is a triple~$(P,U,Q)$ where~$P : A \proarrow C$ and~$Q : B \proarrow D$ are proarrows of~$\A$ and~$\B$ respectively, and~$U \in \apex \circ \Omega^1(P,Q)$ with~$\sigma(U) = K$ and~$\tau(U) = L$.
        \item A cell 
            \[\begin{tikzcd}
            	{(A,K,B)} & {(C,L,D)} \\
            	{(A',K',B')} & {(C',L',D')}
            	\arrow[""{name=0, anchor=center, inner sep=0}, "{(P,U,Q)}"{inner sep=.8ex}, "\shortmid"{marking}, shift left, from=1-1, to=1-2]
            	\arrow["{(a,b)}"', from=1-1, to=2-1]
            	\arrow["{(c,d)}", from=1-2, to=2-2]
            	\arrow[""{name=1, anchor=center, inner sep=0}, "{(P',U',Q')}"'{inner sep=.8ex}, "\shortmid"{marking}, shift right, from=2-1, to=2-2]
            	\arrow[between={0.4}{0.6}, Rightarrow, nfold, from=0, to=1]
            \end{tikzcd}\]
            is a pair~$(p,q)$ where~$p$ and~$q$ are cells from~$\A$ and~$\B$ respectively, with signatures
            \[\begin{tikzcd}
            	A & C & B & D \\
            	{A'} & {C'} & {B'} & {D'}
            	\arrow[""{name=0, anchor=center, inner sep=0}, "P"{inner sep=.8ex}, "\shortmid"{marking}, from=1-1, to=1-2]
            	\arrow["a"', from=1-1, to=2-1]
            	\arrow["c", from=1-2, to=2-2]
            	\arrow[""{name=1, anchor=center, inner sep=0}, "Q"{inner sep=.8ex}, "\shortmid"{marking}, from=1-3, to=1-4]
            	\arrow["b"', from=1-3, to=2-3]
            	\arrow["d", from=1-4, to=2-4]
            	\arrow[""{name=2, anchor=center, inner sep=0}, "P'"'{inner sep=.8ex}, "\shortmid"{marking}, from=2-1, to=2-2]
            	\arrow[""{name=3, anchor=center, inner sep=0}, "{Q'}"'{inner sep=.8ex}, "\shortmid"{marking}, from=2-3, to=2-4]
            	\arrow["p", between={0.4}{0.6}, Rightarrow, nfold, from=0, to=2]
            	\arrow["q", between={0.4}{0.6}, Rightarrow, nfold, from=1, to=3]
            \end{tikzcd}\,\]
            and such that~$\apex \circ \Omega^1(1_P,q)(U) = \apex \circ \Omega^1(p,1_{Q'})(U')$.
            \item Internal identities and composition in~$\TSDCoE(\Omega)^1$ are component-wise.
            \item The external identity associated to an arrow~$(a,b) : (A,K,B) \to (A',K',B')$ is
            \[\begin{tikzcd}
            	{(A,K,B)} &&& {(A,K,B)} \\
            	\\
            	{(A',K',B')} &&& {(A',K',B')}
            	\arrow[""{name=0, anchor=center, inner sep=0}, "{(\I A,\, \apex \cdot \nu (K),\,\I B )}"{inner sep=.8ex}, "\shortmid"{marking}, from=1-1, to=1-4]
            	\arrow["{(a,b)}"', from=1-1, to=3-1]
            	\arrow["{(a,b)}", from=1-4, to=3-4]
            	\arrow[""{name=1, anchor=center, inner sep=0}, "{(\I A',\,\apex \cdot \nu(K'),\,\I B')}"'{inner sep=.8ex}, "\shortmid"{marking}, from=3-1, to=3-4]
            	\arrow["{(\I a,\I b)}", between={0.3}{0.7}, Rightarrow, nfold, from=0, to=1]
            \end{tikzcd}\,.\]
            \item The external composition of proarrows and cells
            \[\begin{tikzcd}
            	{(A,K,B)} && {(C,L,D)} && {(E,M,F)} \\
            	{(A',K',B')} && {(C',L',D')} && {(E',M',F')}
            	\arrow[""{name=0, anchor=center, inner sep=0}, "{(P,U,Q)}"{inner sep=.8ex}, "\shortmid"{marking}, from=1-1, to=1-3]
            	\arrow["{(a,b)}"', from=1-1, to=2-1]
            	\arrow[""{name=1, anchor=center, inner sep=0}, "{(R,V,S)}"{inner sep=.8ex}, "\shortmid"{marking}, from=1-3, to=1-5]
            	\arrow["{(c,d)}"{description}, from=1-3, to=2-3]
            	\arrow["{(e,f)}", from=1-5, to=2-5]
            	\arrow[""{name=2, anchor=center, inner sep=0}, "{(P',U',Q')}"'{inner sep=.8ex}, "\shortmid"{marking}, from=2-1, to=2-3]
            	\arrow[""{name=3, anchor=center, inner sep=0}, "{(R',V',S')}"'{inner sep=.8ex}, "\shortmid"{marking}, from=2-3, to=2-5]
            	\arrow["{(p,q)}"{description}, between={0.2}{0.8}, Rightarrow, nfold, from=0, to=2]
            	\arrow["{(r,s)}"{description}, between={0.2}{0.8}, Rightarrow, nfold, from=1, to=3]
            \end{tikzcd}\]
            is given by 
            \[\begin{tikzcd}
            	{(A,K,B)} &&&& {(E,M,F)} \\
            	{(A',K',B')} &&&& {(E',M',F')}
            	\arrow[""{name=0, anchor=center, inner sep=0}, "{(P \odot R, \apex \cdot \mu (U,V) , Q \odot S)}"{inner sep=.8ex}, "\shortmid"{marking}, from=1-1, to=1-5]
            	\arrow["{(a,b)}"', from=1-1, to=2-1]
            	\arrow["{(e,f)}", from=1-5, to=2-5]
            	\arrow[""{name=1, anchor=center, inner sep=0}, "{(P' \odot R', \apex \cdot \mu (U',V') , Q' \odot S')}"'{inner sep=.8ex}, "\shortmid"{marking}, from=2-1, to=2-5]
            	\arrow["{(p \odot r, q \odot s)}"{description}, between={0.2}{0.8}, Rightarrow, nfold, from=0, to=1]
            \end{tikzcd}\,.\]
            \item The associators and unitors are component-wise from those of~$\A$ and~$\B$.
    \end{itemize}
    This double category comes with evident projections~$\A \xleftarrow{\pi_\A} \TSCoE(\Omega) \xrightarrow{\pi_\B} \B$, which are strict double functors. 
\end{proposition}
\begin{proof}
    That external identities are well defined cells follows from naturality of~$\nu$. That the external composition of two cells is again a well defined cell follows from naturality of~$\mu$. That the associators are well defined cells follows from associativity for~$\mu$. That the left and right unitors are well defined cells follows from left and right unitivity for~$\nu$ respectively.
\end{proof}

\begin{proposition}[Action of~$\TSDCoE$ on morphisms]\label{prop:TSDCoEonMs}
Given a double transformation 
\[\theta : \Omega \Rightarrow \Gamma : \A^{\op} \times \B \to \SSpan\,,\] 
there is a strict double functor~$\TSDCoE(\theta)$ whose action on objects, arrows, proarrows, and cells is as follows.
\[\begin{tikzcd}
	{(A,K,B)} && {(C,L,D)} && {(A,\theta^0(K),B)} && {(C,\theta^0(L),D)} \\
	&& {} && {} \\
	{(A',K',B')} && {(C',L',D')} && {(A',\theta^0(K'),B')} && {(C',\theta^0(L'),D')}
	\arrow[""{name=0, anchor=center, inner sep=0}, "{(P,U,Q)}"{inner sep=.8ex}, "\shortmid"{marking}, from=1-1, to=1-3]
	\arrow["{(a,b)}"', from=1-1, to=3-1]
	\arrow["{(c,d)}", from=1-3, to=3-3]
	\arrow[""{name=1, anchor=center, inner sep=0}, "{(P,\apex \cdot \theta^1(U),Q)}"{inner sep=.8ex}, "\shortmid"{marking}, from=1-5, to=1-7]
	\arrow["{(a,b)}"', from=1-5, to=3-5]
	\arrow["{(c,d)}", from=1-7, to=3-7]
	\arrow[between={0.3}{0.7}, maps to, from=2-3, to=2-5]
	\arrow[""{name=2, anchor=center, inner sep=0}, "{(P',U',Q')}"'{inner sep=.8ex}, "\shortmid"{marking}, from=3-1, to=3-3]
	\arrow[""{name=3, anchor=center, inner sep=0}, "{(P',\apex \cdot \theta^1(U'),Q')}"'{inner sep=.8ex}, "\shortmid"{marking}, from=3-5, to=3-7]
	\arrow["{(p,q)}", between={0.2}{0.8}, Rightarrow, nfold, from=0, to=2]
	\arrow["{(p,q)}", between={0.2}{0.8}, Rightarrow, nfold, from=1, to=3]
\end{tikzcd}\,.\] 
\end{proposition}
\begin{proof}
    Strict functoriality of~$\TSDCoE(\theta)$ follows from functoriality of~$\theta$.
\end{proof}
Note that we have~$\TSDCoE(\Omega)^1 = \TSCoE(\apex \circ \Omega^1)$, so that~$\TSDCoE(\theta)$ is equivalently defined by
\[\TSDCoE(\theta)^0 = \TSCoE(\theta^0) \quad \text{and} \quad \TSDCoE(\theta)^1 = \TSCoE(\apex \cdot \theta^1)\,.\]

The two-sided double category of elements specialises to Par\'e's~\cite[Section 3.7]{Pare} double category of elements when~$\B$ is the terminal double category.

The category~$\Dbl_{\text{str}}$ has equalisers. Concretely, the equaliser of a pair of strict double functors~$\Phi,\Psi : \D \to \E$ can be constructed as the double subcategory of~$\D$ consisting of objects, arrows, proarrows, and cells that have equal images in~$\E$. This collection will be closed under external operations because of the strict functoriality of~$\Phi$ and~$\Psi$, and it will include all associator and unitor cells because~$\Phi$ and~$\Psi$ both preserve associators and unitors. 

Indeed, when~$\A = \B$, we denote by~$\DDiag(\Omega) \to \TSDCoE(\Omega)~$ the equaliser of the projections
\begin{center}
\begin{tikzcd} \TSDCoE(\Omega) \ar[r,shift left,"\pi_\A"] \ar[r,shift right,"\pi_\B"'] & \A \,, \end{tikzcd}
\end{center}
which we call the \emph{diagonal double subcategory} of the two-sided double category of elements associated to~$\Omega$. This constitutes the object component of a functor
\[\DDiag : \Dbl_{\text{lax}}(\A^{\op} \times \A) \to \Dbl_{\text{str}}/\A\,,\]
whose morphism component is defined using the universal property of the equaliser. Concretely, a cell in~$\DDiag(\Omega)$ has the form
\[\begin{tikzcd}
	{(A,K)} && {(B,L)} \\
	{(A',K')} && {(B',L')}
	\arrow[""{name=0, anchor=center, inner sep=0}, "{(P,U)}"{inner sep=.8ex}, "\shortmid"{marking}, from=1-1, to=1-3]
	\arrow["a"', from=1-1, to=2-1]
	\arrow["b", from=1-3, to=2-3]
	\arrow[""{name=1, anchor=center, inner sep=0}, "{(P',U')}"'{inner sep=.8ex}, "\shortmid"{marking}, from=2-1, to=2-3]
	\arrow["p"', between={0.2}{0.8}, Rightarrow, nfold, from=0, to=1]
\end{tikzcd}\]
where:
\begin{itemize}
    \item ~$\begin{tikzcd}
    	A && B \\
    	{A'} && {B'}
    	\arrow[""{name=0, anchor=center, inner sep=0}, "P"{inner sep=.8ex}, "\shortmid"{marking}, from=1-1, to=1-3]
    	\arrow["a"', from=1-1, to=2-1]
    	\arrow["b", from=1-3, to=2-3]
    	\arrow[""{name=1, anchor=center, inner sep=0}, "P'"'{inner sep=.8ex}, "\shortmid"{marking}, from=2-1, to=2-3]
    	\arrow["p"', between={0.2}{0.8}, Rightarrow, nfold, from=0, to=1]
    \end{tikzcd}$
    is a cell from~$\A$;
    \item~$K$,~$L$,~$K'$,  and~$L'$ are elements of~$\Omega^0(A,A)$,~$\Omega^0(B,B)$,~$\Omega^0(A',A')$, and~$\Omega^0(B',B')$, respectively;
    \item~$\Omega^0(a,1_{A'})(K') = \Omega^0(1_A,a)(K)$ and similarly for~$L$ and~$L'$;
    \item~$U$ and~$U'$ are elements of~$\apex \circ \Omega^1(P,P)$ and~$\apex \circ \Omega^1(P',P')$, respectively; and
    \item~$\apex \circ \Omega^1(p,1_{P'})(U') = \apex \circ \Omega^1(1_P,p)(U)$.
\end{itemize}
External composition and identities are defined using~$\mu$ and~$\nu$ as in Proposition~\ref{prop:TSDCoE}. For a double transformation~$\theta$, the strict double functor~$\DDiag(\theta)$ applies~$\theta$ to the `decorations' just as in Proposition~\ref{prop:TSDCoEonMs}.
\section{Applications}\label{sec:apps}
Both of the following applications involve the construction of a certain double category of open systems using~$\DDiag$. The base double category will have certain cospans as proarrows, so that the proarrows of the double category of open systems are recognisable as decorated cospans. 
\subsection{Stronger double categories of cospans}
We generally find that the structure of~$\CCospan$ is not strong enough to act as a base category for our applications. In particular, naturality for the laxity cells of the lax double functors we take as input to~$\TSDCoE$ often relies on a certain `cartesian-ness' that is not specified in~$\CCospan$. To this end, we write~$\CCospanWPB$ for the double subcategory of~$\CCospan$ containing all objects, all arrows, and all proarrows, but only those cells
\[\begin{tikzcd}
	\bullet & \bullet & \bullet \\
	\bullet & \bullet & \bullet
	\arrow[from=1-1, to=1-2]
	\arrow[from=1-1, to=2-1]
	\arrow[from=1-2, to=2-2]
	\arrow[from=1-3, to=1-2]
	\arrow[from=1-3, to=2-3]
	\arrow[from=2-1, to=2-2]
	\arrow[from=2-3, to=2-2]
\end{tikzcd}\]
such that both atomic squares in the above diagram are \emph{weak pullbacks}. Recall that a square is called a weak pullback when it obeys the conditions for a pullback except that the mediating arrow need not be unique. We write~$\CCospanPB$ for the double subcategory of~$\CCospanWPB$ consisting of all objects, all arrows, only those proarrows whose cospans have monic legs, and all cells between these. In particular this means that the squares in the cells are pullbacks.

To be sure that these kinds of proarrows and cells are closed under external composition, we need the following lemma.
\begin{lemma}\label{lem:adh}
    Let 
    \[\begin{tikzcd}
    	X && B && Y \\
    	\\
    	{X'} && {B'} && {Y'}
    	\arrow["x"', from=1-1, to=3-1]
    	\arrow["i"', from=1-3, to=1-1]
    	\arrow["j", from=1-3, to=1-5] 
    	\arrow["b"{description}, from=1-3, to=3-3] 
    	\arrow["y", from=1-5, to=3-5]
    	\arrow["{i'}", from=3-3, to=3-1]
    	\arrow["{j'}"', from=3-3, to=3-5]
    \end{tikzcd}\] 
    be a commutative diagram in~$\Set$ such that each of the atomic squares is a weak pullback. Then each of the squares 
    \[\begin{tikzcd} {X + Y} && {X +_B Y} \\ \\ {X'+Y'} && {X'+_{B'}Y'} \arrow[from=1-1, to=1-3] \arrow["{x + y}"', from=1-1, to=3-1] \arrow["{x +_b y}", from=1-3, to=3-3] \arrow[from=3-1, to=3-3] \end{tikzcd}\,, \,\,
    \begin{tikzcd} {X} && {X +_B Y} \\ \\ {X'} && {X'+_{B'}Y'} \arrow[from=1-1, to=1-3] \arrow["{x}"', from=1-1, to=3-1] \arrow["{x +_b y}", from=1-3, to=3-3] \arrow[from=3-1, to=3-3] \end{tikzcd}\,, \,\,
    \begin{tikzcd} {Y} && {X +_B Y} \\ \\ {Y'} && {X'+_{B'}Y'} \arrow[from=1-1, to=1-3] \arrow["{y}"', from=1-1, to=3-1] \arrow["{x +_b y}", from=1-3, to=3-3] \arrow[from=3-1, to=3-3] \end{tikzcd}
    \] 
    is a weak pullback. If moreover the maps~$i$,~$j$,~$i'$, and~$j'$ are monic, then each of the above squares is a pullback.
\end{lemma}
\begin{proof}
    We start with the left-most square. Let~$z' \in X' + Y'$, let~$w \in X +_B Y$, and suppose that~$q'(z') = (x +_b y)(w)$. We should construct some~$z \in X + Y$ such that~$(x + y)(z) = z'$ and~$q(z) = w$. 
    
    Since~$q$ is surjective, choose a representative~$z_0 \in X + Y$ with~$q(z_0) = w$. Then 
    \[ q' \circ (x + y)(z_0) = (x +_b y) \circ q(z_0) = (x +_b y)(w) = q'(z')\,.\]
    By definition of equality in~$X +_B Y$, it follows that there is some~$n \geq 0$ and finite sequence~$z'_0,...,z'_n \in X' + Y'$ such that:
    \begin{itemize}
        \item if~$z'_k \in X$ then~$z'_{k+1} \in Y$ and there exists some~$\beta' \in B'$ with~$i'(\beta') = z'_k$ and~$j'(\beta') = z'_{k+1}$;
        \item if~$z'_k \in Y$ then~$z'_{k+1} \in X$ and there exists some~$\beta' \in B'$ with~$j'(\beta') = z'_k$ and~$i'(\beta') = z'_{k+1}$;
        \item~$z'_0 = (x + y)(z_0)$, and
        \item~$z'_n = z'$.
    \end{itemize}

    Now take~$z_0$ to be the first term of an inductively defined sequence~$z_0, ..., z_n \in X + Y$ with~$(x + y)(z_k) = z'_k$ and~$q(z_k) = w$ for all~$k$. Indeed, suppose~$z_k$ has been constructed. If~$z_k \in X$, then~$x(z_k) = z'_k \in X'$,~$z'_{k+1} \in Y'$, and for some~$\beta' \in B'$ we have~$z'_k = i'(\beta')$ and~$z'_{k+1} = j'(\beta')$. The weak pullback property of the specified squares gives us some~$\beta \in B$ such that~$i(\beta) = z_k$ and~$b(\beta) = \beta'$. Define~$z_{k+1} := j(\beta)$. Then~$q(z_{k+1}) = q(z_k) = w$ and~$y(z_{k+1}) = j'(\beta') = z'_{k+1}$. If~$z_k \in Y$, then an entirely analogous construction applies.

    Taking~$z := z_n$, we have~$(x+y)(z) = z'$ and~$q(z) = w$.

    If the horizontal maps~$i$ and~$j$ are monic then equality in~$X +_B Y$ is much simpler. Indeed, if~$z$ and~$\bar z$ are two elements of~$X + Y$ with~$q(z) = q(\bar z)$ then either~$z = \bar z$ or else one belongs to~$X$ and one belongs to~$Y$. In the latter case, clearly~$(x + y)(z) \neq (x + y)(\bar z)$. Hence,~$z = z_n$ must be the unique simultaneous solution of~$(x + y)(z) = z'$ and~$q(z) = w$, and the square is a pullback.

    The remaining squares can be expressed as the composite squares
    \[\begin{tikzcd}
    	X & {X+Y} & {X+_BY} \\
    	{X'} & {X'+Y'} & {X'+_{B'}Y'}
    	\arrow[from=1-1, to=1-2]
    	\arrow[from=1-1, to=2-1]
    	\arrow[from=1-2, to=1-3]
    	\arrow[from=1-2, to=2-2]
    	\arrow[from=1-3, to=2-3]
    	\arrow[from=2-1, to=2-2]
    	\arrow[from=2-2, to=2-3]
    \end{tikzcd} \quad \text{and} \quad
    \begin{tikzcd}
    	Y & {X+Y} & {X+_BY} \\
    	{Y'} & {X'+Y'} & {X'+_{B'}Y'}
    	\arrow[from=1-1, to=1-2]
    	\arrow[from=1-1, to=2-1]
    	\arrow[from=1-2, to=1-3]
    	\arrow[from=1-2, to=2-2]
    	\arrow[from=1-3, to=2-3]
    	\arrow[from=2-1, to=2-2]
    	\arrow[from=2-2, to=2-3]
    \end{tikzcd}\,.
    \]
    The left square of each composite is a pullback. It is a standard result that the composition of two weak pullbacks is a weak pullback, and the composition of two pullbacks is a pullback.
\end{proof}

\begin{corollary}
    The double subcategories 
    \[\CCospanPB \hookrightarrow \CCospanWPB \hookrightarrow \CCospan\] are well-defined. 
\end{corollary}
\begin{proof}
    Clearly any globular isomorphism cell will satisfy the properties required for it to be present in each of the proposed double subcategories. It remains to check that the same is true for all external identities and that the properties are closed under external composition.

    In~$\CCospan$, the external identity on an arrow~$A \to A'$ is the cell
    \[\begin{tikzcd}
    	A & A & A \\
    	{A'} & {A'} & {A'}
    	\arrow[no head, from=1-1, to=1-2]
    	\arrow[shift left, no head, from=1-1, to=1-2]
    	\arrow[from=1-1, to=2-1]
    	\arrow[no head, from=1-2, to=1-3]
    	\arrow[shift left, no head, from=1-2, to=1-3]
    	\arrow[from=1-2, to=2-2]
    	\arrow[from=1-3, to=2-3]
    	\arrow[no head, from=2-1, to=2-2]
    	\arrow[shift left, no head, from=2-1, to=2-2]
    	\arrow[no head, from=2-2, to=2-3]
    	\arrow[shift left, no head, from=2-2, to=2-3]
    \end{tikzcd}\,,\]
    whose atomic squares are weak pullbacks and whose horizontal maps are monic.

    Given composable cells
    \[\begin{tikzcd}
    	A & X & B \\
    	{A'} & {X'} & {B'}
    	\arrow[from=1-1, to=1-2]
    	\arrow[from=1-1, to=2-1]
    	\arrow[from=1-2, to=2-2]
    	\arrow[from=1-3, to=1-2]
    	\arrow[from=1-3, to=2-3]
    	\arrow[from=2-1, to=2-2]
    	\arrow[from=2-3, to=2-2]
    \end{tikzcd} \quad \text{and} \quad
    \begin{tikzcd}
    	B & Y & C \\
    	{B'} & {Y'} & {C'}
    	\arrow[from=1-1, to=1-2]
    	\arrow[from=1-1, to=2-1]
    	\arrow[from=1-2, to=2-2]
    	\arrow[from=1-3, to=1-2]
    	\arrow[from=1-3, to=2-3]
    	\arrow[from=2-1, to=2-2]
    	\arrow[from=2-3, to=2-2]
    \end{tikzcd}
    \]
    in~$\CCospanWPB$, the external composite is formed as
    \[\begin{tikzcd}
    	A & X & {X +_BY} & Y & C \\
    	{A'} & {X'} & {X'+_{B'}Y'} & {Y'} & {C'}
    	\arrow[from=1-1, to=1-2]
    	\arrow[from=1-1, to=2-1]
    	\arrow[from=1-2, to=1-3]
    	\arrow[from=1-2, to=2-2]
    	\arrow[from=1-3, to=2-3]
    	\arrow[from=1-4, to=1-3]
    	\arrow[from=1-4, to=2-4]
    	\arrow[from=1-5, to=1-4]
    	\arrow[from=1-5, to=2-5]
    	\arrow[from=2-1, to=2-2]
    	\arrow[from=2-2, to=2-3]
    	\arrow[from=2-4, to=2-3]
    	\arrow[from=2-5, to=2-4]
    \end{tikzcd}\,.\]
    By Lemma~\ref{lem:adh}, each of the atomic squares is a weak pullback and so the composite is also in~$\CCospanWPB$. If, moreover, the horizontal maps are monic, then clearly~$X \to X +_B Y$ and all similar inclusions into pushouts are monic (since, for example,~$\Set$ is \emph{adhesive}). Hence, the horizontal maps in the composite are also monic.
\end{proof}

By requiring all sets to be finite, we obtain the double subcategory
\[\FinCCospanPB \hookrightarrow \CCospanPB\,.\]

Having defined the double categories~$\CCospanWPB$ and~$\FinCCospanPB$, and having established that their definitions are sound, we can proceed with two applications in which first~$\CCospanWPB$ and then~$\FinCCospanPB$ are the base categories for particular lax double functors
\[\CCospanWPB^{\op} \times \CCospanWPB \to \SSpan\]
and then
\[\FinCCospanPB^{\op} \times \FinCCospanPB \to \SSpan\,.\]
We write~$\CospanWPB := \CCospanWPB^1$ and~$\FinCospanPB := \FinCCospanPB^1$.

\subsection{Open social systems and their positional reductions}\label{sec:dc_of_ss}
Social systems may be modelled by multi-coloured \emph{directed graphs} or \emph{relations} on a given set of individuals. Each edge of the graph or pair in the relation encodes a social relationship of the type represented by its colour --- `parent of', `sister of', `client of', `boss of', \emph{etc}. 

There are at least two flavours of analysis that one can carry out on such graphs: \emph{role analysis} and \emph{positional analysis}. Role analysis is concerned with relationships between individuals that arise by traversing edges and keeping track of the colours used. More formally, considering the edges of a given colour as a relation on the set of individuals, role analysis is concerned with the semigroup generated by these relations, where composition is the usual composition of relations. For example, we might give the name `aunt of' to the composition of `sister of' followed by `parent of'. Positional analysis is concerned with `classes' or `positions' held by individuals in the network. More formally, it is concerned with certain equivalence relations on, or quotients of, the set of nodes. For example, in a family tree, individuals may be classified by the generation to which they belong.

Exactly which quotients are of interest in positional analysis is a matter of balance between, on the one hand, allowing diverse and interesting positions to appear and, on the other hand, respecting the network structure so that they are meaningful. One way to judge the extent to which a quotient respects relevant network structure is to look at compatibility with the semigroup of roles. For example, graph homomorphisms are generally not considered to respect enough network structure to be good candidates for inducing position quotients, since the quotient of a set of individuals by the equivalence relation induced by a surjective (multi-coloured) graph homomorphism does not necessarily induce a quotient of the semigroup of roles. 

Motamed \emph{et al.}~\cite{motamed26} consider the utility of universal coalgebra in this context. An~$n$-coloured directed graph can be encoded as a collection of~$n$ coalgebras of the covariant powerset functor~$\Pscr : \Set \to \Set$ on the set of individuals --- each coalgebra sends an individual to its set of outgoing neighbours under the relevant colour. One of their key insights is that, in this context, the quotient of a model by a so-called \emph{regular equivalence} is exactly a quotient by the relation induced by a map that is a surjective coalgebra homomorphism for each colour. Motamed \emph{et al.} call these maps \emph{positional reductions}, and they explain that such a quotient is strong enough to induce a quotient of the semigroup of roles yet relaxed enough to be able to detect interesting positions. To broaden the scope slightly, from now on we will drop the surjective condition from positional reductions, noting that it can be added back in to everything that follows if desired.

For our purposes, it is convenient to work in the category $\Rel$. That is, we think of an $n$-coloured graph as a $n$-tuple $(u_i : X \to X)_{i = 1,...,n}$ of endomorphisms on a given set of individuals $X$ in $\Rel$. In this context, positional reductions have a particularly neat characterisation; a positional reduction $(u_i : X \to X) \to (u'_i : X' \to X')$ is a map $x : X \to X'$ such that $u'_i \circ x = x \circ u_i$ for each $i$, as morphisms in $\Rel$. This characterisation comes from the fact that, using the obvious equivalence of $\Pscr$-Kleisli morphisms and relations, commutativity of the square on the left in $\Set$ is equivalent to the commutativity of the square on the right in $\Rel$ in the diagram below.
\[
\begin{tikzcd}
	X & {\Pscr(Y)} && X & Y \\
	{X'} & {\Pscr(Y')} && {X'} & {Y'}
	\arrow["u", from=1-1, to=1-2]
	\arrow["x"', from=1-1, to=2-1]
	\arrow["{\Pscr(y)}", from=1-2, to=2-2]
	\arrow["u", from=1-4, to=1-5]
	\arrow["x"', from=1-4, to=2-4]
	\arrow["y", from=1-5, to=2-5]
	\arrow["{u'}"', from=2-1, to=2-2]
	\arrow["u'"', from=2-4, to=2-5]
\end{tikzcd}\,.
\]

Even when they are studying the same `society', different social scientists will write down different social networks at different times, depending on their knowledge and intentions at the time that they write it down. The questions we address in this section are:
\begin{enumerate}[(A)]
    \item Given two different networks that intend to describe the same society, how and when can they be composed to produce a network that represents the sum of the information contained in each? 
    \item Given such a method of composition, if each network comes with a positional reduction, how and when do these induce a positional reduction on the composite network?
\end{enumerate}

The well-established theory of decorated cospans provides one of the (perhaps many) possible ways to answer (A). Indeed, by identifying the nodes in the two networks that in fact refer to the same individuals `out there in nature', we can instantiate two networks as composable morphisms in the category of cospans decorated by~$n$-coloured graphs.

To answer question (B), we aim to build a double category whose proarrows are cospans decorated by social systems ($n$-tuples of endomorphisms in $\Rel$), whose cells are certain positional reductions, and whose external composition on proarrows performs the usual composition of decorated cospans. 

Before establishing the correct input to~$\DDiag$ in Proposition~\ref{prop:app1} to come, we first record a lemma that will be used similarly to Lemma~\ref{lem:bc_for_R} in Section~\ref{sec:dc_of_de} to come. It can be thought of as a kind of Beck-Chevalley condition for relations. Recall that the transpose of a relation $f : X \to Y$, denoted $f^\dagger : Y \to X$, is obtained by reversing the direction of each related pair of elements.

\begin{lemma}\label{lem:bc_for_P}
    Let
    \[\begin{tikzcd}
    	X & Y \\
    	Z & W
    	\arrow["a", from=1-1, to=1-2]
    	\arrow["b"', from=1-1, to=2-1]
    	\arrow["c", from=1-2, to=2-2]
    	\arrow["d"', from=2-1, to=2-2]
    \end{tikzcd}\]
    be a commutative square in~$\Set$. Then the following are equivalent.
    \begin{enumerate}[(i)]
        \item The square is a weak pullback. \label{wpbci}
        \item The square
    \[\begin{tikzcd}
    	\Pscr(X) & Y \\
    	\Pscr(Z) & W
    	\arrow["{\Pscr(b)}"', from=1-1, to=2-1]
    	\arrow["{a^{-1}}"', from=1-2, to=1-1]
    	\arrow["{c}", from=1-2, to=2-2]
    	\arrow["{d^{-1}}", from=2-2, to=2-1]
    \end{tikzcd}\]
    commutes in $\Set$. \label{wpbcii}
        \item The square
        \[\begin{tikzcd}
    	X & Y \\
    	Z & W
    	\arrow["b"', from=1-1, to=2-1]
    	\arrow["{a^\dagger}"', from=1-2, to=1-1]
    	\arrow["{c}", from=1-2, to=2-2]
    	\arrow["{d^\dagger}", from=2-2, to=2-1]
    \end{tikzcd}\]
    commutes in $\Rel$. \label{wpbciii}
    \end{enumerate}
\end{lemma}
\begin{proof}
We will prove \ref{wpbci} $\iff$ \ref{wpbcii} and leave \ref{wpbcii} $\iff$ \ref{wpbciii} to the reader. 

Commutativity of the original square gives~$\Pscr(b)\circ a^{-1}(y) \subseteq d^{-1}\circ c (y)$ for any~$y \in Y$. So equality is obtained if and only if~$z \in d^{-1}\circ c (y)$ implies~$z \in \Pscr(b)\circ a^{-1}(y)$. But~$z \in d^{-1}\circ c (y)$ if and only if~$d(z) = c(y)$, and~$z \in \Pscr(b)\circ a^{-1}(y)$ if and only if there exists some~$x \in X$ with~$a(x) = y$ and~$b(x) = z$. Hence, equality of sets is obtained if and only if the square is in fact a weak pullback.
\end{proof}
Our input to~$\DDiag$ is now established by the following result.
\begin{proposition}\label{prop:app1}
    There is a lax double functor 
    \[\nNet = ((\nNet)^0, (\nNet)^1, \mu, \nu) : (\CCospanWPB)^{\op} \times \CCospanWPB \to \SSpan\] 
    given by:
    \begin{enumerate}[(i)]
        \item~$(\nNet)^0 : \Set^{\op} \times \Set \to \Set$ is constant at a singleton. \label{pkl0}
        \item~$\apex \circ (\nNet)^1 : \CospanWPB^{\op} \times \CospanWPB \to \Set$ is~$\Rel(\blank,\blank) \circ \apex$ where $\Rel(\blank,\blank)$ is the restriction of the hom functor of $\Rel$ to $\Set \hookrightarrow \Rel$. \label{pkl1}
        \item The apex map of the component of~$\mu$ at composable cospans 
        \[\begin{tikzcd}
        	& {X_1} && {Y_1} & \\
        	{\bullet} && {B_1} && {\bullet}
        	\arrow[from=2-1, to=1-2]
        	\arrow[from=2-3, to=1-2]
        	\arrow[from=2-3, to=1-4]
        	\arrow[from=2-5, to=1-4]
        \end{tikzcd}\]
        and
        \[\begin{tikzcd}
        	& {X_2} && {Y_2} & \\
        	{\bullet} && {B_2} && {\bullet}
        	\arrow[from=2-1, to=1-2]
        	\arrow[from=2-3, to=1-2]
        	\arrow[from=2-3, to=1-4]
        	\arrow[from=2-5, to=1-4]
        \end{tikzcd}\]
        is the map~$\Rel(X_1, X_2) \times \Rel(Y_1, Y_2) \to \Rel(X_1 +_{B_1} Y_1, X_2 +_{B_2} Y_2)$ that sends a pair $(k : X_1 \to X_2, l : Y_1 \to Y_2)$
        to the composition $q_2 \circ (k + l) \circ (q_1)^\dagger$ where $q_1$ and $q_2$ are the appropriate quotient maps. \label{phi-pkl}
        \item The apex map of the component of~$\nu$ at a pair of sets~$(A_1,A_2)$ is the map~$\{\star\} \to \Rel(A_1,A_2)$ sending the unique element~$\star$ to the empty relation~$0 : A_1 \to A_2$.\label{ups-pkl}
    \end{enumerate}
\end{proposition}
\begin{proof}
$\nNet^1$ is determined by~\ref{pkl0} and~\ref{pkl1} together with domain and codomain compatibility. The data~$\mu$ and~$\nu$ are determined by~\ref{phi-pkl} and~\ref{ups-pkl} respectively, together with the stipulation that their components are globular.

The thematic part of the proof is showing naturality of~$\mu$. To this end, let
\[\begin{tikzcd}
	\bullet & {X_1} & {B_1} & {Y_1} & \bullet \\
	\bullet & {X'_1} & {B'_1} & {Y'_1} & \bullet
	\arrow[from=1-1, to=1-2]
	\arrow[to=1-1, from=2-1]
	\arrow["{x_1}"', to=1-2, from=2-2]
	\arrow[from=1-3, to=1-2]
	\arrow[from=1-3, to=1-4]
	\arrow["{b_1}"', to=1-3, from=2-3]
	\arrow["{y_1}"', to=1-4, from=2-4]
	\arrow[from=1-5, to=1-4]
	\arrow[to=1-5, from=2-5]
	\arrow[from=2-1, to=2-2]
	\arrow[from=2-3, to=2-2]
	\arrow[from=2-3, to=2-4]
	\arrow[from=2-5, to=2-4]
\end{tikzcd}
\quad \text{and} \quad 
\begin{tikzcd}
	\bullet & {X_2} & {B_2} & {Y_2} & \bullet \\
	\bullet & {X'_2} & {B'_2} & {Y'_2} & \bullet
	\arrow[from=1-1, to=1-2]
	\arrow[from=1-1, to=2-1]
	\arrow["{x_2}"', from=1-2, to=2-2]
	\arrow[from=1-3, to=1-2]
	\arrow[from=1-3, to=1-4]
	\arrow["{b_2}"', from=1-3, to=2-3]
	\arrow["{y_2}"', from=1-4, to=2-4]
	\arrow[from=1-5, to=1-4]
	\arrow[from=1-5, to=2-5]
	\arrow[from=2-1, to=2-2]
	\arrow[from=2-3, to=2-2]
	\arrow[from=2-3, to=2-4]
	\arrow[from=2-5, to=2-4]
\end{tikzcd}
\]
be two pairs of composable cells in~$\CCospanWPB$. We should show that the square
\begin{equation}
    \label{nat_square}
    \begin{tikzcd}[cramped]
	{\Rel(X_1,X_2) \times \Rel(Y_1,Y_2)} && {\Rel(X_1 +_{B_1}Y_1, X_2 +_{B_2}Y_2)} \\
	\\
	{\Rel(X'_1,X'_2) \times \Rel(Y'_1,Y'_2)} && {\Rel(X'_1 +_{B'_1}Y'_1, X'_2 +_{B'_2}Y'_2)}
	\arrow[from=1-1, to=1-3]
	\arrow["{\Rel(x_1,x_2)\times \Rel(y_1,y_2)}"', from=1-1, to=3-1]
	\arrow["{\Rel(x_1 +_{b_1} y_1, x_2 +_{b_2} y_2)}", from=1-3, to=3-3]
	\arrow[from=3-1, to=3-3]
\end{tikzcd}
\end{equation}
commutes, where the horizontal arrows are as in~\ref{phi-pkl}. Indeed, let $(k,l)  \in \Rel(X_1,X_2) \times \Rel(Y_1,Y_2)$ and recall from Lemma~\ref{lem:adh} that the square
\[\begin{tikzcd}
	{X_1' + Y_1'} & {X_1' +_{B_1'}Y_1'} \\
	{X_1 + Y_1} & {X_1 +_{B_1} Y_1}
	\arrow["{q_1'}", from=1-1, to=1-2]
	\arrow["{x_1 + y_1}"', from=1-1, to=2-1]
	\arrow["{x_1 +_{b_1} y_1}", from=1-2, to=2-2]
	\arrow["{q_1}"', from=2-1, to=2-2]
\end{tikzcd}\]
is a weak pullback. It follows from Lemma~\ref{lem:bc_for_P} that
\begin{align*}
    (x_2 +_{b_2} y_2) \circ (q_2)\circ (k + l)\circ (q_1)^\dagger \circ (x_1 +_{b_1} y_1) &= q_2' \circ (x_2 + y_2)\circ (k + l)\circ (x_1 + y_1)\circ q_1'^\dagger\\ &= q_2'\circ (x_2\circ k \circ x_1 + y_2 \circ l \circ y_1)\circ q_1'^\dagger
\end{align*}
as required.

Naturality of~$\nu$ is much easier, since pre/post composing any relation with an empty relation is again empty. 

To check associativity, let
\[\begin{tikzcd}
	\bullet & {X_j} & {B_j} & {Y_j} & {C_j} & {Z_j} & \bullet
	\arrow[from=1-1, to=1-2]
	\arrow[from=1-3, to=1-2]
	\arrow[from=1-3, to=1-4]
	\arrow[from=1-5, to=1-4]
	\arrow[from=1-5, to=1-6]
    \arrow[from=1-7, to=1-6]
\end{tikzcd}\]
for $j = 1,2$ be two triples of composable proarrows in~$\CCospanWPB$, and let 
\[(k,l,m) \in \Rel(X_1,X_2) \times \Rel(Y_1,Y_2) \times \Rel(Z_1,Z_2)\,.\]
Then, suppressing cannonical associators in $\CCospan$, we have
\begin{align*}
    \mu \circ (\mu \times 1) : (k,l,m)  &\mapsto q_{C_2} \circ (q_{B_2} \circ (k + l) \circ q_{B_1}^\dagger + m) \circ q_{C_1}^\dagger \\ &= q_{C_2} \circ (q_{B_2} + 1) \circ (k + l + m) \circ (q_{B_1} + 1)^\dagger \circ q_{C_1}^\dagger \\ &= p_2 \circ (k + l + m) \circ p_1^\dagger
\end{align*}
and similarly
\begin{align*}
    \mu \circ (1 \times \mu) : (k,l,m) &\mapsto q_{B_2} \circ (k + q_{C_2} \circ (l + m) \circ q_{C_1}^\dagger) \circ q_{B_1}^\dagger \\ &= q_{B_2} \circ (1 + q_{C_2}) \circ (k + l + m) \circ (1 + q_{C_1})^\dagger \circ q_{B_1}^\dagger \\ &= p_2 \circ (k + l + m) \circ p_1^\dagger\,,
\end{align*}
where~$p_j : X_j + Y_j + Z_j \to X_j +_{B_j} Y_j +_{C_j} Z_j$ is the appropriate triple-quotient.

To check unitivity, let~$(A_1,A_2)$ be a pair of sets and let~$A_j \to X_j \leftarrow B_j$ for $j = 1,2$ be cospans. The (apex of the) left unitor of~$\CCospanWPB$ at a cospan~$A_j \to X_j \leftarrow B_j$ is the canonical bijection~$\lambda_j : A_j +_{A_j} X_j \to X_j$. Since~$\op$ reverses cells, the left unitor of~$\CCospanWPB^{\op} \times \CCospanWPB$ at
\[
(A_1 \to X_1 \leftarrow B_1, A_2 \to X_2 \leftarrow B_2)
\]
is $(\lambda_1^{-1}, \lambda_2)$. The action of~$\Rel(\lambda_1^{-1}, \lambda_2)$ is~$k \mapsto \lambda_2 \circ k \circ \lambda_1^{-1}$, computed in~$\Rel$. But in~$\Rel$, the inverse of a bijection is its transpose, so left unitivity for~$\nu$ amounts to the equation
\[
  \lambda_2 \circ \mu(\nu, l) \circ \lambda_1^\dagger = l\,, \qquad \text{for all } l \in \Rel(X_1,X_2)\,.
\]
(The unitor of~$\SSpan$ is canonical and plays no further role.)

To verify this equation, write~$\iota_{X_j} : X_j \to A_j + X_j$ for the coproduct inclusion and~$r_j := \lambda_j \circ q_j = [\,f_j, 1_{X_j}\,] : A_j + X_j \to X_j$ for the composite of the quotient~$q_j : A_j + X_j \to A_j +_{A_j} X_j$ with~$\lambda_j$, where~$f_j : A_j \to X_j$ is the left leg of the cospan. Then~$r_j \circ \iota_{X_j} = 1_{X_j}$. Now~$\nu$ is the empty relation, and the relation~$0 + l : A_1 + X_1 \to A_2 + X_2$ relates nothing in the~$A_1$ summand and acts as~$l$ on the~$X_1$ summand, that is,
\[
  0 + l = \iota_{X_2} \circ l \circ \iota_{X_1}^\dagger\,.
\]
It follows that
\[
  \lambda_2 \circ \mu(\nu, l) \circ \lambda_1^\dagger
  = r_2 \circ (0 + l) \circ r_1^\dagger
  = (r_2 \circ \iota_{X_2}) \circ l \circ (r_1 \circ \iota_{X_1})^\dagger
  = l\,,
\]
as required. Right unitivity is identical, with the roles of the two summands exchanged.
\end{proof}

Although we avoid spelling this out in detail in order to simplify notation, for each natural number~$n$, the above argument easily generalises so that there is a lax double functor~$\nNet^n$ similar to~$\nNet$ except that~$\apex \circ (\nNet^n)^1 = (\Rel(\blank,\blank))^n \circ \apex$. In other words, a pair of apexes $(X_1,X_2)$ is sent to the set of~$n$-tuples of relations $X_1 \to X_2$. The diagonal double subcategory of the associated two-sided double category of elements is the structure that we are aiming for, as recorded in the next corollary.
\begin{corollary}
    There is a double category for which:
    \begin{itemize}
    \item an object is a set;
    \item an arrow~$A \to A'$ is a map;
    \item a proarrow~$A \proarrow B$ is a pair 
    \[(A \rightarrow X \leftarrow B, (u_i)_{i = 1, \dots n})\,,\]
    where each~$u_i$ is a relation~$X \to X$.
    \item a cell 
    \[\begin{tikzcd}
    	A && B \\
    	{A'} && {B'}
    	\arrow[""{name=0, anchor=center, inner sep=0}, "{(A \rightarrow X \leftarrow B, (u_i))}"{inner sep=.8ex}, "\shortmid"{marking}, from=1-1, to=1-3]
    	\arrow["a"', from=1-1, to=2-1]
    	\arrow["b", from=1-3, to=2-3]
    	\arrow[""{name=1, anchor=center, inner sep=0}, "{(A' \rightarrow X' \leftarrow B', (u'_i))}"', from=2-1, to=2-3]
    	\arrow[between={0.2}{0.8}, Rightarrow, nfold, from=0, to=1]
    \end{tikzcd}\]
    is a map~$x : X \to X'$ such that the diagram
    \[\begin{tikzcd}
    	A & X & B \\
    	{A'} & {X'} & {B'}
    	\arrow[from=1-1, to=1-2]
    	\arrow["a"', from=1-1, to=2-1]
    	\arrow["x"', from=1-2, to=2-2]
    	\arrow[from=1-3, to=1-2]
    	\arrow["b", from=1-3, to=2-3]
    	\arrow[from=2-1, to=2-2]
    	\arrow[from=2-3, to=2-2]
    \end{tikzcd}\]
    commutes, each of its atomic squares are weak pullbacks, and the square
    \[\begin{tikzcd}
    	X & {X} \\
    	{X'} & {X'}
    	\arrow["{u_i}", from=1-1, to=1-2]
    	\arrow["x"', from=1-1, to=2-1]
    	\arrow["{x}", from=1-2, to=2-2]
    	\arrow["{u'_i}"', from=2-1, to=2-2]
    \end{tikzcd}\]
    commutes in $\Rel$ for each~$i$; 
    \item internal composition and identities are component-wise;
    \item the external composition of cells
    \[\begin{tikzcd}
    	A && B && C \\
    	{A'} && {B'} && {C'}
    	\arrow[""{name=0, anchor=center, inner sep=0}, "{(A \rightarrow X \leftarrow B, (u_i))}"{inner sep=.8ex}, "\shortmid"{marking}, from=1-1, to=1-3]
    	\arrow["a"', from=1-1, to=2-1]
    	\arrow[""{name=1, anchor=center, inner sep=0}, "{(B \rightarrow Y \leftarrow C, (v_i))}"{inner sep=.8ex}, "\shortmid"{marking}, from=1-3, to=1-5]
    	\arrow["b"', from=1-3, to=2-3]
    	\arrow["c", from=1-5, to=2-5]
    	\arrow[""{name=2, anchor=center, inner sep=0}, "{(A' \rightarrow X' \leftarrow B', (u'_i))}"'{inner sep=.8ex}, "\shortmid"{marking}, from=2-1, to=2-3]
    	\arrow[""{name=3, anchor=center, inner sep=0}, "{(B' \rightarrow Y' \leftarrow C', (v'_i))}"'{inner sep=.8ex}, "\shortmid"{marking}, from=2-3, to=2-5]
    	\arrow["x"', between={0.2}{0.8}, Rightarrow, nfold, from=0, to=2]
    	\arrow["y", between={0.2}{0.8}, Rightarrow, nfold, from=1, to=3]
    \end{tikzcd}\]
    is the cell
    \[\begin{tikzcd}
    	A &&& C \\
    	{A'} &&& {C'}
    	\arrow[""{name=0, anchor=center, inner sep=0}, "{(A \rightarrow X +_B Y \leftarrow C, (u_i \odot_B v_i))}"{inner sep=.8ex}, "\shortmid"{marking}, from=1-1, to=1-4]
    	\arrow["a"', from=1-1, to=2-1]
    	\arrow["c", from=1-4, to=2-4]
    	\arrow[""{name=1, anchor=center, inner sep=0}, "{(A' \rightarrow X'+_{B'}Y' \leftarrow C', (u'_i \odot_{B'} v'_i))}"'{inner sep=.8ex}, "\shortmid"{marking}, from=2-1, to=2-4]
    	\arrow["{x+_by}"', between={0.2}{0.8}, Rightarrow, nfold, from=0, to=1]
    \end{tikzcd}\,,\]
    where, for example,~$u_i \odot_B v_i := (q_2) \circ (u_i + v_i)\circ (q_1)^\dagger$.
    \item the external identity associated with an arrow~$a : A \to A'$ is the cell
    \[\begin{tikzcd}
    	A && A \\
    	{A'} && {A'}
    	\arrow[""{name=0, anchor=center, inner sep=0}, "{(A = A = A, 0)}"{inner sep=.8ex}, "\shortmid"{marking}, from=1-1, to=1-3]
    	\arrow["a"', from=1-1, to=2-1]
    	\arrow["a", from=1-3, to=2-3]
    	\arrow[""{name=1, anchor=center, inner sep=0}, "{(A' = A' = A', 0)}"'{inner sep=.8ex}, "\shortmid"{marking}, from=2-1, to=2-3]
    	\arrow["a", between={0.2}{0.8}, Rightarrow, nfold, from=0, to=1]
    \end{tikzcd}\,.\]
\end{itemize}
\end{corollary}
\begin{proof}
    Take the double category~$\DDiag(\nNet^n)$.
\end{proof}

\subsection{Example: composition of food webs}

We now give an example of the external composition of positional reductions for open networks in action. Although it stretches the definition of `social network' somewhat, we find that ecology is a good source of simple but expressive examples. Indeed, a \emph{food web} is a 1-coloured relation on a set whose elements represent species\footnote{By `species' we only mean `type of organism', which may or may not be consistent with the biological definition in any given case.} present in a given habitat and whose edges encode the relation `eats'.

\begin{figure}[h]
    \centering
    \begin{subfigure}[c]{0.48\textwidth}
        \centering
        \diagram{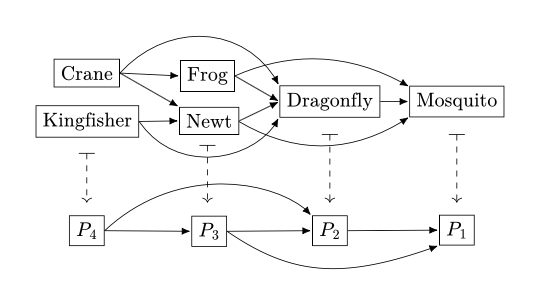}
        \caption{Alice's food web and positional reduction.}
        \label{fig:webA}
    \end{subfigure}%
    \hspace{\colsep}%
    \begin{subfigure}[c]{0.48\textwidth}
        \centering
        \diagram{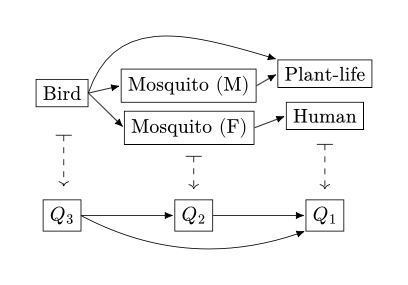}
        \caption{Bob's food web and positional reduction.}
        \label{fig:webB}
    \end{subfigure}
    \vspace{\rowsep}
    \begin{subfigure}[c]{0.48\textwidth}
        \centering
        \diagram{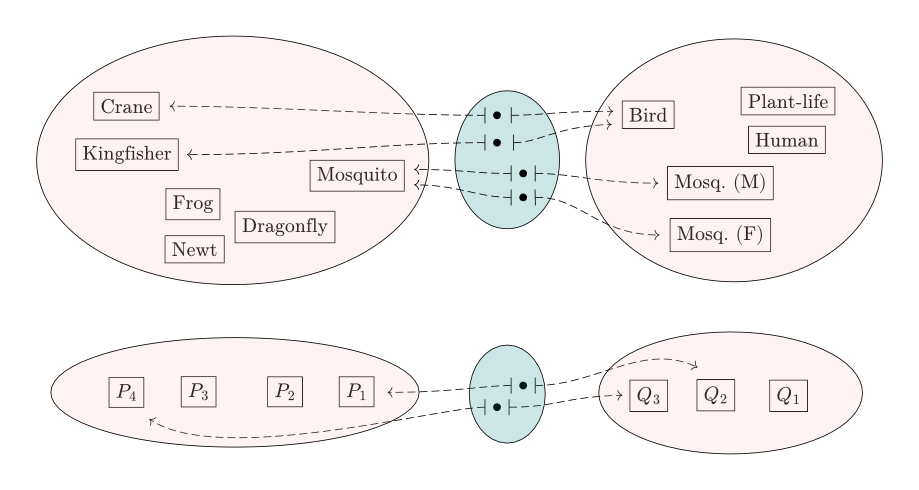}
        \caption{The maps underlying the instantiation of Alice's and Bob's models as composable cells. The maps~$x$,~$b$, and~$y$ are shown by vertical alignment.}
        \label{fig:maps}
    \end{subfigure}%
    \hspace{\colsep}%
    \begin{subfigure}[c]{0.48\textwidth}
        \centering
        \diagram{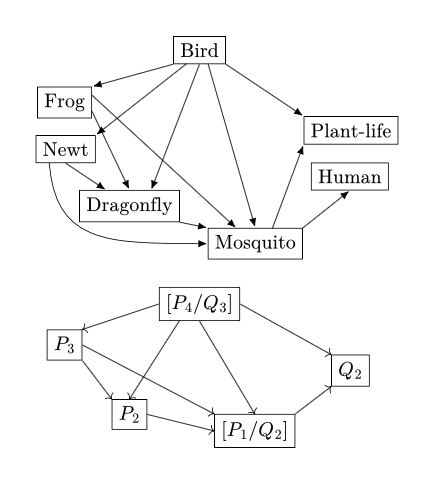}
        \caption{The induced positional reduction on the composite web, whose underlying map of sets is shown by vertical alignment.}
        \label{fig:composite}
    \end{subfigure}
    \caption{Depictions of data relevant to the food web example}
\end{figure}

We imagine that ecologists Alice and Bob, initially working separately, are interested in modelling a certain habitat with food webs. After surveying the habitat for a week, Alice identifies a set of species~$X$ and writes down the food web~$u \in \Rel(X,X)$ depicted at the top of Figure~\ref{fig:webA}. Her web comes with a positional reduction~$x : X \to X'$ whose codomain is the net~$u' \in \Rel(X', X')$ depicted at the bottom of Figure~\ref{fig:webA}. 

Meanwhile, Bob has identified a set of species~$Y$ and has written down the food web~$v \in \Rel(Y,Y)$ depicted at the top of Figure~\ref{fig:webB}. His web comes with a positional reduction~$y : Y \to Y'$ whose codomain is the net~$v' \in \Rel(Y',Y')$ depicted at the bottom of Figure~\ref{fig:webB}. 
    
On comparing methods, Alice and Bob find that some of the species labels included in their models refer to the same organisms `out there' in the habitat. Both models reference birds, although Alice's model is more granular than Bob's in this respect as it distinguishes Cranes and Kingfishers, and both models reference mosquitoes, although Bob's model is more granular than Alice in this respect as it distinguishes male and female mosquitoes. 

These comparisons motivate the instantiation of~$u$ and~$v$ as the `decorations' of composable decorated cospans
    \[
    \emptyset \xproarrow{(\emptyset \to X \leftarrow B,u)} B \xproarrow{(B \to Y \leftarrow \emptyset,v)} \emptyset
    \]
in~$\DDiag(\nNet)$. The non-trivial maps in the underlying diagram of sets \[\emptyset \rightarrow X \leftarrow B \rightarrow Y \leftarrow \emptyset\] 
are depicted at the top of Figure~\ref{fig:maps}. The web that decorates the composite~$\emptyset \proarrow \emptyset$ is depicted at the top of Figure~\ref{fig:composite}.
    
Now, do the positional reductions on the two webs induce a positional reduction on the composite web? The answer is yes; we can instantiate the reductions as composable cells 
    \[\begin{tikzcd}
    	\emptyset && B && \emptyset \\
    	\emptyset && {B'} && \emptyset
    	\arrow[""{name=0, anchor=center, inner sep=0}, "{(\emptyset \rightarrow X \leftarrow B, u)}"{inner sep=.8ex}, "\shortmid"{marking}, from=1-1, to=1-3]
    	\arrow[from=1-1, to=2-1]
    	\arrow[""{name=1, anchor=center, inner sep=0}, "{(B \rightarrow Y \leftarrow \emptyset, v)}"{inner sep=.8ex}, "\shortmid"{marking}, from=1-3, to=1-5]
    	\arrow["b"', from=1-3, to=2-3]
    	\arrow[from=1-5, to=2-5]
    	\arrow[""{name=2, anchor=center, inner sep=0}, "{(\emptyset \rightarrow X' \leftarrow B', u')}"'{inner sep=.8ex}, "\shortmid"{marking}, from=2-1, to=2-3]
    	\arrow[""{name=3, anchor=center, inner sep=0}, "{(B' \rightarrow Y' \leftarrow \emptyset, v')}"'{inner sep=.8ex}, "\shortmid"{marking}, from=2-3, to=2-5]
    	\arrow["x"', between={0.2}{0.8}, Rightarrow, nfold, from=0, to=2]
    	\arrow["y"', between={0.2}{0.8}, Rightarrow, nfold, from=1, to=3]
    \end{tikzcd}\]
    The non-trivial maps in the underlying diagram
    \[\begin{tikzcd}
    	\emptyset & X & B & Y & \emptyset \\
    	\emptyset & {X'} & {B'} & {Y'} & \emptyset
    	\arrow[from=1-1, to=1-2]
    	\arrow[from=1-1, to=2-1]
    	\arrow["x"', from=1-2, to=2-2]
    	\arrow[from=1-3, to=1-2]
    	\arrow[from=1-3, to=1-4]
    	\arrow["b"', from=1-3, to=2-3]
    	\arrow["y"', from=1-4, to=2-4]
    	\arrow[from=1-5, to=1-4]
    	\arrow[from=1-5, to=2-5]
    	\arrow[from=2-1, to=2-2]
    	\arrow[from=2-3, to=2-2]
    	\arrow[from=2-3, to=2-4]
    	\arrow[from=2-5, to=2-4]
    \end{tikzcd}\]
are depicted in Figure~\ref{fig:maps}. The atomic squares are weak pullbacks; the means, for example, that a species of $X$ sent into the image of $B'$ must already be consistently labelled by $B$. The composite cell is the positional reduction depicted in Figure~\ref{fig:composite}.

\subsection{Open systems of differential equations and their coarse-grainings}\label{sec:dc_of_de}
Given a map between finite sets~$f : X \to Y$, recall that there is a map~$f_* : \R^X \to \R^Y$ called the \emph{pushforward along~$f$} given by
    \[f_*(\alpha)(y) := \sum_{x \in f^{-1}(y)}\alpha(x).\]
The action~$(\blank)_*$ is the morphism component of a covariant functor~$\FinSet \to \Set$ whose object component is~$\R^{(\blank)}$. On the other hand, the \emph{pullback along~$f$} is the map~$f^* : \R^Y \to \R^X$ given by 
\[
f^*(\beta)(x) = \beta(f(x))\,.
\]
The action~$(\blank)^*$ is the morphism component of a functor~$\FinSet^{\op} \to \Set$ whose object component is also~$\R^{(\blank)}$.

Suppose that some finite set~$X$ represents the set of quantities, measured by real numbers, that specify the  current state of some physical system. In other words, the current state of this system is encoded by an element of~$\R^X$. A trajectory over some time-interval~$I \subset \R$ is then a map~$I \to \R^X$. A system of autonomous first-order differential equations that this trajectory may or may not satisfy is encoded by a map~$v : \R^X \to \R^X$; a differentiable trajectory~$x : I \to \R^X$ satisfies the equations if, and only if,
\[x'(t) = v(x(t))\]
for every~$t \in I$. 

There are at least two useful notions of morphism between autonomous systems of first-order differential equations encoded by vector fields~$\R^X \to \R^X$. The first is a map~$f : X \to X'$ such that the square
\[\begin{tikzcd}
	{\R^X} & {\R^X} \\
	{\R^{X'}} & {\R^{X'}}
	\arrow[from=1-1, to=1-2]
	\arrow["{f_*}", from=1-2, to=2-2]
	\arrow["{f^*}", from=2-1, to=1-1]
	\arrow[from=2-1, to=2-2]
\end{tikzcd}\]
commutes. The category of vector fields and morphisms like this is the category of elements of the functor~$\FinSet^{\op} \to \Set$ sending~$X$ to the set of maps~$\R^X \to \R^X$ and sending a map~$f : X \to X'$ in~$\FinSet$ to the map~$v \mapsto f_* \circ v \circ f^*$ in~$\Set$. Building on this idea, Baez~\cite{Baez26} constructs a double category of cospans decorated by such systems with such morphisms as cells using the double category of elements construction. 

The second notion of morphism is a map~$f : X \to X'$ such that the square
\begin{equation}\label{eq:coarse}
    \begin{tikzcd}
	{\R^X} & {\R^X} \\
	{\R^{X'}} & {\R^{X'}}
	\arrow[from=1-1, to=1-2]
	\arrow["{f_*}"', from=1-1, to=2-1]
	\arrow["{f_*}", from=1-2, to=2-2]
	\arrow[from=2-1, to=2-2]
    \end{tikzcd}
\end{equation}
commutes. When the vector fields are linear and \emph{infinitesimal stochastic}, this is what Baez and Courser call a \emph{coarse-graining of Markov processes}.

The category~$\Diag(\Sys{\R^{(\blank)}})$ (per Example~\ref{ex:TSCoE}) has systems of autonomous first-order differential equations as objects. A morphism is a \emph{coarse-graining}, which is to say it is of the latter kind. If we think of the underlying map~$f : X \to X'$ as collecting quantities in~$X$ into `types' or `classes' labelled by quantities in~$X'$, then the fact that the diagram~(\ref{eq:coarse}) commutes can be interpreted: \emph{the sum of the rates of change of each quantity in a class is the rate of change of the sum of those quantities}.

It is well known from, for example,~\cite{open_reac,open_stockflow,Baez26} that systems of differential equations can be `opened up' using the decorated cospan approach. It is then natural to ask: when does a coarse graining on two open systems induce a coarse graining on their composition? Baez and Courser~\cite[Theorem 4.4]{Courser} gave an answer to this question by constructing a double category whose proarrows are open dynamical systems and whose cells are certain coarse-grainings. In this section, we recover their construction using~$\DDiag$.  
    
We first recall a lemma that describes a kind of Beck-Chevalley condition for~$\R^{(\blank)}$. 
\begin{lemma}\cite[Lemma 4.3]{Courser}\label{lem:bc_for_R}
    For any pullback square
    \[\begin{tikzcd}
    	X & Y \\
    	Z & W
    	\arrow["a", from=1-1, to=1-2]
    	\arrow["b"', from=1-1, to=2-1]
    	\arrow["\lrcorner"{anchor=center, pos=0.125}, draw=none, from=1-1, to=2-2]
    	\arrow["c", from=1-2, to=2-2]
    	\arrow["d"', from=2-1, to=2-2]
    \end{tikzcd}\]
    in~$\FinSet$, the square
    \[\begin{tikzcd}
    	\R^X & \R^Y \\
    	\R^Z & \R^W
    	\arrow["{b_*}"', from=1-1, to=2-1]
    	\arrow["{a^*}"', from=1-2, to=1-1]
    	\arrow["{c_*}", from=1-2, to=2-2]
    	\arrow["{d^*}", from=2-2, to=2-1]
    \end{tikzcd}\]
    commutes.
\end{lemma}
Our input to~$\DDiag$ is now established by the following result.
\begin{proposition}
    There is a lax double functor 
    \[\SSys = ((\SSys)^0,(\SSys)^1,\mu,\nu) : (\FinCCospanPB)^{\op} \times \FinCCospanPB \to \SSpan\] 
    with laxity data~$\mu$ and unity data~$\nu$ determined by the following.
    \begin{enumerate}[(i)]
        \item~$(\SSys)^0 : \FinSet^{\op} \times \FinSet \to \Set$ is constant at a singleton. \label{SysR0}
        \item~$\apex \circ (\SSys)^1 : \FinCospanPB^{\op} \times \FinCospanPB \to \Set$ is~$\Sys{\R^{(\blank)}} \circ (\apex \times \apex)$ per Example~\ref{ex:TSCoE}. \label{SysR1}
        \item The apex map of the component of~$\mu$ at composable cospans 
        \[\begin{tikzcd}
        	& {X_1} && {Y_1} & \\
        	{\bullet} && {B_1} && {\bullet}
        	\arrow[from=2-1, to=1-2]
        	\arrow[from=2-3, to=1-2]
        	\arrow[from=2-3, to=1-4]
        	\arrow[from=2-5, to=1-4]
        \end{tikzcd}\]
        and
        \[\begin{tikzcd}
        	& {X_2} && {Y_2} & \\
        	{\bullet} && {B_2} && {\bullet}
        	\arrow[from=2-1, to=1-2]
        	\arrow[from=2-3, to=1-2]
        	\arrow[from=2-3, to=1-4]
        	\arrow[from=2-5, to=1-4]
        \end{tikzcd}\]
        is the map~$\Sys{\R^{(\blank)}}(X_1, X_2) \times \Sys{\R^{(\blank)}}(Y_1, Y_2) \to \Sys{\R^{(\blank)}}(X_1 +_{B_1} Y_1, X_2 +_{B_2} Y_2)$ that sends a pair 
        \[(k : \R^{X_1} \to \R^{X_2}, l : \R^{Y_1} \to \R^{Y_2})\] 
        to the composition
        \[\R^{X_1 +_{B_1} Y_1} \xrightarrow{q^*} \R^{X_1 + Y_1} \cong \R^{X_1}\times\R^{Y_1} \xrightarrow{k \times l} \R^{X_2} \times \R^{Y_2} \cong \R^{X_2+Y_2}\xrightarrow{q_*} \R^{X_2 +_{B_2} Y_2}\,.\]\label{phi-SysR}
        \item The apex map of the component of~$\nu$ at a pair of sets~$(A_1,A_2)$ is the map~$\{\star\} \to \Sys{\R^{(\blank)}}(A_1,A_2)$ sending the unique element~$\star$ to the system~$0 : \R^{A_1} \to \R^{A_2}$ that is constant at the zero vector.\label{ups-SysR}
    \end{enumerate}
\end{proposition}
\begin{proof}
The proof is the same as that of Proposition~\ref{prop:app1}, with the following dictionary: every quotient $q$ is replaced by $q_*$, every dagger of a quotient $q^\dagger$ is replaced by $q^*$, $+$ is replaced by $\times$ (via $\mathbb{R}^{X+Y} \cong \mathbb{R}^X \times \mathbb{R}^Y$), and Lemma~\ref{lem:bc_for_P}\ref{wpbciii} is replaced by Lemma~\ref{lem:bc_for_R}. The property $\lambda^\dagger = \lambda^{-1}$ for a bijection $\lambda$ used in the unitivity argument becomes $(\lambda_*)^{-1} = \lambda^*$.
\end{proof}

\begin{corollary}
    There is a double category for which:
    \begin{itemize}
    \item an object is a set;
    \item an arrow~$A \to A'$ is a map;
    \item a proarrow~$A \proarrow B$ is a pair 
    \[(A \rightarrow X \leftarrow B, u)\,,\]
    where each~$u$ is a map~$\R^X \to \R^X$;
    \item a cell 
    \[\begin{tikzcd}
    	A && B \\
    	{A'} && {B'}
    	\arrow[""{name=0, anchor=center, inner sep=0}, "{(A \rightarrow X \leftarrow B, u)}"{inner sep=.8ex}, "\shortmid"{marking}, from=1-1, to=1-3]
    	\arrow["a"', from=1-1, to=2-1]
    	\arrow["b", from=1-3, to=2-3]
    	\arrow[""{name=1, anchor=center, inner sep=0}, "{(A' \rightarrow X' \leftarrow B', u'_i)}"', from=2-1, to=2-3]
    	\arrow[between={0.2}{0.8}, Rightarrow, nfold, from=0, to=1]
    \end{tikzcd}\]
    is a map~$x : X \to X'$ such that the diagram
    \[\begin{tikzcd}
    	A & X & B \\
    	{A'} & {X'} & {B'}
    	\arrow[from=1-1, to=1-2]
    	\arrow["a"', from=1-1, to=2-1]
    	\arrow["\lrcorner"{anchor=center, pos=0.125}, draw=none, from=1-1, to=2-2]
    	\arrow["x"', from=1-2, to=2-2]
    	\arrow[from=1-3, to=1-2]
    	\arrow["\lrcorner"{anchor=center, pos=0.125, rotate=-90}, draw=none, from=1-3, to=2-2]
    	\arrow["b", from=1-3, to=2-3]
    	\arrow[from=2-1, to=2-2]
    	\arrow[from=2-3, to=2-2]
    \end{tikzcd}\]
    commutes, the horizontal maps are monic, the indicated squares are pullbacks, and the square
    \[\begin{tikzcd}
    	\R^X & {\R^X} \\
    	{\R^{X'}} & {\R^{X'}}
    	\arrow["{u}", from=1-1, to=1-2]
    	\arrow["x"', from=1-1, to=2-1]
    	\arrow["{x_*}", from=1-2, to=2-2]
    	\arrow["{u'}"', from=2-1, to=2-2]
    \end{tikzcd}\]
    commutes; 
    \item internal composition and identities are component-wise;
    \item the external composition of cells
    \[\begin{tikzcd}
    	A && B && C \\
    	{A'} && {B'} && {C'}
    	\arrow[""{name=0, anchor=center, inner sep=0}, "{(A \rightarrow X \leftarrow B, u)}"{inner sep=.8ex}, "\shortmid"{marking}, from=1-1, to=1-3]
    	\arrow["a"', from=1-1, to=2-1]
    	\arrow[""{name=1, anchor=center, inner sep=0}, "{(B \rightarrow Y \leftarrow C, v)}"{inner sep=.8ex}, "\shortmid"{marking}, from=1-3, to=1-5]
    	\arrow["b"', from=1-3, to=2-3]
    	\arrow["c", from=1-5, to=2-5]
    	\arrow[""{name=2, anchor=center, inner sep=0}, "{(A' \rightarrow X' \leftarrow B', u')}"'{inner sep=.8ex}, "\shortmid"{marking}, from=2-1, to=2-3]
    	\arrow[""{name=3, anchor=center, inner sep=0}, "{(B' \rightarrow Y' \leftarrow C', v')}"'{inner sep=.8ex}, "\shortmid"{marking}, from=2-3, to=2-5]
    	\arrow["x"', between={0.2}{0.8}, Rightarrow, nfold, from=0, to=2]
    	\arrow["y", between={0.2}{0.8}, Rightarrow, nfold, from=1, to=3]
    \end{tikzcd}\]
    is the cell
    \[\begin{tikzcd}
    	A &&& C \\
    	{A'} &&& {C'}
    	\arrow[""{name=0, anchor=center, inner sep=0}, "{(A \rightarrow X +_B Y \leftarrow C, (u \odot_B v))}"{inner sep=.8ex}, "\shortmid"{marking}, from=1-1, to=1-4]
    	\arrow["a"', from=1-1, to=2-1]
    	\arrow["c", from=1-4, to=2-4]
    	\arrow[""{name=1, anchor=center, inner sep=0}, "{(A' \rightarrow X'+_{B'}Y' \leftarrow C', (u' \odot_{B'} v'))}"'{inner sep=.8ex}, "\shortmid"{marking}, from=2-1, to=2-4]
    	\arrow["{x+_by}"', between={0.2}{0.8}, Rightarrow, nfold, from=0, to=1]
    \end{tikzcd}\,,\]
    where, for example,~$u \odot_B v$ is the composition
    \[\R^{X +_B Y} \xrightarrow{q^*} \R^{X + Y} \cong \R^X \times \R^Y \xrightarrow{u \times v} \R^X \times \R^Y \cong \R^{X + Y} \xrightarrow{q_*} \R^{X +_B Y}\,;\]
    \item the external identity associated with an arrow~$a : A \to A'$ is the cell
    \[\begin{tikzcd}
    	A && A \\
    	{A'} && {A'}
    	\arrow[""{name=0, anchor=center, inner sep=0}, "{(A = A = A, 0)}"{inner sep=.8ex}, "\shortmid"{marking}, from=1-1, to=1-3]
    	\arrow["a"', from=1-1, to=2-1]
    	\arrow["a", from=1-3, to=2-3]
    	\arrow[""{name=1, anchor=center, inner sep=0}, "{(A' = A' = A', 0)}"'{inner sep=.8ex}, "\shortmid"{marking}, from=2-1, to=2-3]
    	\arrow["a", between={0.2}{0.8}, Rightarrow, nfold, from=0, to=1]
    \end{tikzcd}\,.\]
\end{itemize}
\end{corollary}
\begin{proof}
    Take the double category~$\DDiag(\SSys)$.
\end{proof}

\section{A representation theorem for two-sided discrete double fibrations}\label{sec:rep_thm}
In this section, we follow the template of Lambert's account of discrete double fibrations by defining two-sided discrete double fibrations and proving a representation theorem. 

Lambert defines a discrete double fibration as a category internal to a category of discrete fibrations, and finds that these have a simple characterisation as double functors whose components are both discrete fibrations. Our approach starts slightly differently; we take Street's~\cite{Street} representational definition of a two-sided discrete fibration internal to a 2-category as our `ground truth' for what such a two-sided discrete double fibration should be. Happily, we find that they also have a simple characterisation as spans in~$\Dbl_{\text{str}}$ whose components are both two-sided discrete fibrations.

\subsection{Two-sided discrete fibrations}
Below we recall the notion of a two-sided discrete fibration, which is a certain kind of span in~$\Cat$. We then spell out in detail the route to the standard representation theorem for two-sided discrete fibrations; we take the time to do this because we will reference the constructions involved in our double-categorical version of events. 

\begin{definition}\label{def:TSDF}
    A span~$\Acal \xleftarrow{\Phi} \Kcal \xrightarrow{\Psi} \Bcal$ in~$\Cat$ is a \emph{two-sided discrete fibration} (TSDF) if, and only if, the following statements all hold:
    \begin{enumerate}[(i)]
        \item for each object~$K$ of~$\Kcal$, each morphism in~$\Acal$ with codomain~$\Phi(K)$ has a unique lift in~$\Kcal$ that has codomain~$K$ and is sent to an identity by~$\Psi$;
        \item for each object~$K$ of~$\Kcal$, each morphism in~$\Bcal$ with domain~$\Psi(K)$ has a unique lift in~$\Kcal$ that has domain~$K$ and is sent to an identity by~$\Phi$;
        \item for each morphism~$k : K \to K'$ of~$\Kcal$, the domain of the lift of~$\Phi(k)$ over~$K'$ equals the codomain of the lift of~$\Psi(k)$ over~$K$, and their composite equals~$k$. \label{compat}
    \end{enumerate}
\end{definition}
We denote by~$\TSDFib(\Acal,\Bcal) \hookrightarrow \Spanop(\Acal,\Bcal)$ the full subcategory of two-sided discrete fibrations.
\begin{proposition}\label{prop:TSCoE_is_TSDF}
    For any functor~$\Omega : \Acal^{\op} \times \Bcal \to \Set$, the two-sided category of elements~$\Acal \xleftarrow{\pi_{\Acal}} \TSCoE(\Omega) \xrightarrow{\pi_{\Bcal}} \Bcal$ is a two-sided discrete fibration.
\end{proposition}
\begin{proof}
    Let~$(A,K,B)$ be an object of~$\TSCoE(\Omega)$. For a morphism~$a : A' \to A$ of~$\Acal$, the unique lift with codomain~$(A,K,B)$ in the fibre of~$\pi_{\Bcal}$ over~$B$ is 
    \[(a, 1_{B}) : (A', \Omega(a, 1_B)(K), B) \to (A, K, B)\,.\]
    For a morphism~$b : B \to B'$ of~$\Bcal$, the unique lift with domain~$(A,K,B)$ in the fibre of~$\pi_{\Acal}$ over~$A$ is
    \[(1_A,b) : (A, K, B) \to (A, \Omega(1_A, b)(K), B')\,.\qedhere\]
\end{proof}
There is also a functor that turns two-sided discrete fibrations back into profunctors.
\begin{definition}\label{def:[]}
The profunctor~$[\Phi,\Psi] : \Acal^{\op} \times \Bcal \to \Set$ associated to a TSDF
\[\Acal \xleftarrow{\Phi} \Kcal \xrightarrow{\Psi} \Bcal\]
acts on objects by 
\[(A,B) \mapsto \{K \in \operatorname{Ob}(\Kcal) | (\Phi(K) = A) \wedge (\Psi(K) = B)\}\,.\]
The contravariant action afforded by a morphism~$a : A' \to A$ maps an element~$K \in [\Phi,\Psi](A,B)$ to the domain of the unique lift of~$a$ with codomain~$K$ in the fibre of~$\Psi$ over~$B$, which is an element of~$[\Phi,\Psi](A',B)$. The covariant action afforded by a morphism~$b : B \to B'$ maps an element~$K \in [\Phi,\Psi](A,B)$ to the codomain of the unique lift of~$b$ with domain~$K$ in the fibre of~$\Phi$ over~$A$, which is an element of~$[\Phi,\Psi](A,B')$.

That these two actions are functorial follows from uniqueness of lifts. That they commute with each other follows from condition (iii) of Definition~\ref{def:TSDF}.

Given a morphism of TSDFs 
\[\begin{tikzcd}
	&& \Kcal && \\
	\Acal &&&& \Bcal \\
	&& {\Kcal'}
	\arrow["\Phi"', from=1-3, to=2-1]
	\arrow["\Psi", from=1-3, to=2-5]
	\arrow["\Theta"{description}, from=1-3, to=3-3]
	\arrow["{\Phi'}"', from=2-1, to=3-3]
	\arrow["{\Psi'}", from=2-5, to=3-3]
\end{tikzcd}\,,\] 
the natural transformation~$[\Theta] : [\Phi,\Psi] \to [\Phi',\Psi']$ has components that are simply restrictions of~$\Theta$ itself. 
\end{definition}
Next we record a useful lemma that describes the action of~$[\Phi,\Psi]$ along certain isomorphisms. 
\begin{lemma}\label{lem:transport}
    Let~$\Acal \xleftarrow{\Phi} \Kcal \xrightarrow{\Psi} \Bcal$ be a two-sided discrete fibration, let~$k : U \to U'$ be a morphism in~$\Kcal$ such that~$a := \Phi k$ and~$b := \Psi k$ are isomorphisms. Then 
    \[[\Phi,\Psi](a^{-1},b)(U) = U'\]
\end{lemma}
\begin{proof}
    Condition~\ref{compat} in Definition~\ref{def:TSDF} says that~$[\Phi,\Psi](1,b)(U) = [\Phi,\Psi](a,1)(U')$. Hence 
    \begin{align*}
        [\Phi,\Psi](a^{-1},b)(U) = [\Phi,\Psi](a^{-1},1) \circ [\Phi,\Psi](1,b)(U) &= [\Phi,\Psi](a^{-1},1) \circ [\Phi,\Psi](a,1)(U') \\ &= [\Phi,\Psi](a \circ a^{-1},1)(U') \\ &= U'
    \end{align*}
\end{proof}
The standard representation theorem for two-sided discrete fibrations follows.
\begin{theorem}[See for example Theorem 2.3.2 of~\cite{Riehl}]\label{thm:rep1}
    There is an equivalence of categories
    \[ \Cat(\Acal^{\op}\times \Bcal, \Set) \simeq \TSDFib(\Acal,\Bcal)\]
    whose left-to-right component is~$\TSCoE$ and whose right-to-left component is~$[\blank]$.  
\end{theorem}
\begin{proof}
    There is a natural isomorphism~$\eta : 1_{[\Acal^{\op}\times \Bcal, \Set]} \cong [\blank] \circ \TSCoE$ whose component at a functor~$\Omega$ is the natural isomorphism 
    \[\eta_{\Omega} : \Omega \cong [\pi_{\Acal}, \pi_{\Bcal}]\] 
    whose component at~$(A,B)$ identifies~$K$ with~$(A,K,B)$. 
    
    There is also a natural isomorphism~$\epsilon : 1_{\TSDFib(\Acal,\Bcal)} \cong \TSCoE \circ [\blank]$ whose component at the fibration~$\Acal \xleftarrow{\Phi} \Kcal \xrightarrow{\Psi} \Bcal$ is the functor 
    \[\epsilon_{\Phi,\Psi} : \Kcal \cong \TSCoE([\Phi,\Psi])\] 
    that sends
    \[\begin{tikzcd}
    	K \\
    	{K'}
    	\arrow["k"', from=1-1, to=2-1]
    \end{tikzcd}
    \quad \text{to} \quad
    \begin{tikzcd}
    	{(\Phi(K),K,\Psi(K))} \\
    	{(\Phi(K'),K',\Psi(K'))}
    	\arrow["{(\Phi(k), \Psi(k))}", from=1-1, to=2-1]
    \end{tikzcd}\,.\]
     This functor is an isomorphism. Its inverse sends a morphism~$(a,b) : (A,K,B) \to (A',K',B')$ in~$\TSCoE([\Phi,\Psi])$ to the composition of the unique lift of~$b$ with domain~$K$ in the fibre of~$\Phi$ over~$A$ followed by the unique lift of~$a$ with codomain~$K'$ in the fibre of~$\Psi$ over~$B'$. These are composable because of the defining property of a morphism in~$\TSCoE([\Phi,\Psi])$.
\end{proof}

\subsection{Two-sided discrete double fibrations}
The first step in our double categorical treatment of the above ideas is choosing a ground-truth for the definition of two-sided discrete double fibration. Street~\cite{Street} defines two-sided discrete fibrations internal to a 2-category representationally; a natural choice for us is to take a two-sided discrete double fibration to be a two-sided discrete fibration internal to~$\Dbl_{\text{str}}$. We are motivated to undertake the extra bookkeeping required in allowing arbitrary double categories onto the stage (as opposed to only \emph{strict} double categories, whose associators and unitors are identities) by the `pseudo-ness' present in our applications. 
\begin{definition}\label{def:TSDDF}
    A two-sided discrete double fibration (TSDDF) is a span
    \[\A \xleftarrow{\Phi} \K \xrightarrow{\Psi} \B\]
    in~$\Dbl_{\text{str}}$ such that for every double category~$\X$, the span
    \[\Dbl_{\text{str}}(\X, \A) \xleftarrow{\Dbl_{\text{str}}(\X,\Phi)} \Dbl_{\text{str}}(\X,\K) \xrightarrow{\Dbl_{\text{str}}(\X,\Psi)} \Dbl_{\text{str}}(\X,\B)\]
    in~$\Cat$ is a two-sided discrete fibration.
\end{definition}
We denote by $\TSDDFib(\A,\B)$ the full subcatogory of $\Spanop(\A,\B)$ in $\Dbl_{\text{str}}$ consisting of only the TSDDFs. 

As it happens, a span in~$\Dbl_{\text{str}}$ is a TSDDF exactly when its object/arrow and proarrow/cell component spans are two-sided discrete fibrations. Our proof of this fact will use the following representing double categories for~$(\blank)^0$ and~$(\blank)^1$. This is where the cost of not restricting attention to strict double categories is felt the most; the corresponding representing double categories in the strict case are much simpler to define.
\begin{lemma}\label{lem:repdcs}
    There exist double categories~$\Rep_0$ and~$\Rep_1$ along with isomorphisms of categories
    \[\Dbl_{\text{str}}(\Rep_0,\D) \cong \D^0 \quad \text{and} \quad \Dbl_{\text{str}}(\Rep_1,\D) \cong \D^1\]
    both natural in~$\D$. 
\end{lemma}
\begin{proof}
    Define~$\Rep_0$ as follows. There is a unique object~$\star$ and a unique arrow~$1_\star$. A proarrow is a nonempty formal formula built from a single letter~$i$ and a formal binary operation~$\blank \odot \blank$. There is exactly one cell between every pair of proarrows (which is necessarily globular). External composition is~$(f,g) \mapsto f \odot g$ on proarrows and is the only thing it can be on cells. The external identity is~$\star \mapsto i$. Associator and unitors are the only things they can be.
    
    An object~$D$ of~$\D^0$ uniquely determines a strict double functor~$\Phi_D : \Rep_0 \to \D$ such that~$\star \mapsto D$. Indeed, once this action on the object is chosen, we must have~$i \mapsto \I(D)$, and the action on all other proarrows is determined by strict functoriality. A cell~$f \to f'$ is sent to the canonical structural cell~$\Phi_D(f) \to \Phi_D(f')$. To see that such a cell exists, induct on any formula~$g$ to get a cell~$t_g : \Phi_D(g) \to \Phi_D(i)$, then take~$t_{f'}^{-1} \circ t_f$; we say `canonical' because of Mac Lane coherence for the monoidal category~$\D^1(D,D)$, which also clears up compatibility of~$\Phi_D$ with associators and unitors in~$\D$. A morphism~$d : D \to D'$ of~$\D^0$ uniquely determines the double transformation~$\phi_d : \Phi_D \to \Phi_{D'}$ whose component at the one-letter proarrow~$i : \star \proarrow \star$ is the cell~$\I(d)$. This correspondence is functorial because~$\I$ is functorial. The inverse to this operation sends~$\phi : \Phi \to \Phi'$ to~$\phi^0_{\star} : \Phi^0(\star) \to \Phi'^0(\star)$.

    Define~$\Rep_1$ as follows. The object/arrow category is discrete with two objects,~$S$ and~$T$. The proarrows~$S \proarrow S$ are nonempty formal formulas built from a letter~$i_S$ and binary operation~$\odot$. The proarrows~$T \proarrow T$ are nonempty formulas built from a letter~$i_T$ and the same~$\odot$. The proarrows~$S \proarrow T$ are formulas built from three letters~$i_S$,~$m$,~$i_T$ and the same~$\odot$ such that there is exactly one~$m$, every~$i_S$ appears to the left of~$m$, and every~$i_T$ appears to the right of~$m$. There are no proarrows~$T \proarrow S$. There is a unique cell between any two proarrows of the same type (which is necessarily globular). External composition is~$(f,g) \mapsto f \odot g$ on proarrows and is the only thing it can be on cells. The external identity on~$S$ is~$i_S$ and on~$T$ is~$i_T$. The associator and unitors are the only things they can be. 
    
    An object~$P$ of~$\D^1$ (a proarrow of~$\D$) uniquely determines a strict double functor~$\Phi_P : \Rep_1 \to \D$ such that~$m \mapsto P$. Indeed, compatibility with external domain and codomain then forces~$S \mapsto \src P$ and~$T \mapsto \tgt P$, and strict functoriality then determines the action on every other proarrow. A cell between proarrows~$S \proarrow T$ is sent to the canonical comparison cell in~$\D$, which again exists by an induction argument and is `canonical' by Mac Lane coherence for the bicategory of proarrows and globular cells in~$\D$. A morphism~$p : P \to P'$ uniquely determines a double transformation whose component at the one-letter proarrow~$m : S \proarrow T$ is~$p$. Compatibility with~$\src$ and~$\tgt$ then forces the components at~$S$ and~$T$ to be~$\src p$ and~$\tgt p$ respectively. The inverse to this operation sends~$\phi : \Phi \implies \Phi'$ to~$\phi^1_{m} : \Phi^1(m) \to \Phi'^1(m)$.

    Naturality in both cases is a simple consequence of strict functoriality for the morphisms of~$\Dbl_{\text{str}}$.
\end{proof}

\begin{proposition}\label{prop:TSDDF}
    A span~$\A \xleftarrow{\Phi} \K \xrightarrow{\Psi} \B$ in~$\Dbl_{\text{str}}$ is a two-sided discrete double fibration if, and only if, 
    \[\A^0 \xleftarrow{\Phi^0} \K^0 \xrightarrow {\Psi^0} \B^0 \quad \text{and} \quad \A^1 \xleftarrow{\Phi^1} \K^1 \xrightarrow{\Psi^1} \B^1\] 
    are two-sided discrete fibrations internal to~$\Cat$.
\end{proposition}
\begin{proof}
    On the one hand, suppose that~$\A \xleftarrow{\Phi} \K \xrightarrow{\Psi} \B$ is a TSDDF. By Lemma~\ref{lem:repdcs}, for both~$j \in \{0,1\}$ we have an isomorphism of spans 
    \[\begin{tikzcd}
    	{\A^j} && {\K^j} && {\B^j} \\
    	{\Dbl_{\text{str}}(\Rep_j,\A)} && {\Dbl_{\text{str}}(\Rep_j,\K)} && {\Dbl_{\text{str}}(\Rep_j,\B)}
    	\arrow["\cong"{marking, allow upside down}, draw=none, from=1-1, to=2-1]
    	\arrow["{\Phi^j}"', from=1-3, to=1-1]
    	\arrow["{\Psi^j}", from=1-3, to=1-5]
    	\arrow["\cong"{marking, allow upside down}, draw=none, from=1-3, to=2-3]
    	\arrow["\cong"{marking, allow upside down}, draw=none, from=1-5, to=2-5]
    	\arrow["{\Dbl_{\text{str}}(\Rep_j,\Phi)}", from=2-3, to=2-1]
    	\arrow["{\Dbl_{\text{str}}(\Rep_j,\Psi)}"', from=2-3, to=2-5]
    \end{tikzcd}\,\]
    in~$\Cat$. 

    On the other hand, for a span~$\A \xleftarrow{\Phi} \K \xrightarrow{\Psi} \B$ in~$\Dbl_{\text{str}}$, suppose that~$\A^0 \xleftarrow{\Phi^0} \K^0 \xrightarrow {\Psi^0} \B^0$ and~$\A^1 \xleftarrow{\Phi^1} \K^1 \xrightarrow{\Psi^1} \B^1$ are TSDFs. With a view to constructing a lift on the left side of the span, let~$\Theta : \X \to \K$ be a strict double functor and let~$\lambda : \Lambda \Rightarrow \Phi \circ \Theta$ be some double transformation. 
    
    Consider the unique natural transformation~$\overline{\lambda^0}$ with codomain~$\Theta^0$ such that 
    \begin{align*}
        \Phi^0 \cdot \overline{\lambda^0} = \lambda^0 \text{  and  } \Psi^0 \cdot \overline{\lambda^0} = 1_{\Psi^0 \circ \Theta^0}\,,
    \end{align*}
    and call the domain of this natural transformation~$\overline{\Lambda^0}$.
    
    Consider also the unique natural transformation~$\overline{\lambda^1}$ with codomain~$\Theta^1$ such that 
    \begin{align*}
        \Phi^1 \cdot \overline{\lambda^1} = \lambda^1 \text{  and  } \Psi^1 \cdot \overline{\lambda^1} = 1_{\Psi^1 \circ \Theta^1}\,,
    \end{align*}
    and call the domain of this natural transformation~$\overline{\Lambda^1}$.

    We should show that~$(\overline{\Lambda^0}, \overline{\Lambda^1})$ constitutes a strict double functor~$\overline{\Lambda} : \X \to \K$ and that~$(\overline{\lambda^0}, \overline{\lambda^1})$ constitutes a double transformation~$\overline{\Lambda} \Rightarrow \Theta$. Uniqueness will be immediate from the uniqueness of the components. 
    
    We first simultaneously check the compatibility of~$(\overline{\Lambda^0},\overline{\Lambda^1})$ and~$(\overline{\lambda_0},\overline{\lambda_1})$ with external domain and codomain functors. We are required to show that
    \begin{align}\label{src_eq}
        \src^\K \cdot \overline{\lambda^1} = \overline{\lambda^0} \cdot \src^\X
    \end{align}
    and
    \begin{align}\label{tgt_eq}
        \tgt^\K \cdot \overline{\lambda^1} = \overline{\lambda^0} \cdot \tgt^\X
    \end{align}
    as morphisms in~$\Cat(\X^1,\K^0)$ (and so, in particular, that they have equal domain functors).

    Using the uniqueness of lifts for the relevant TSDF, together with the fact that the codomain functors ($\src^\K \circ \Theta^1 = \Theta^0 \circ \src^\X$ and~$\tgt^\K \circ \Theta^1 = \Theta^0 \circ \tgt^\X$) are equal, it will be enough to show that the left and right sides have equal images under~$\Cat(\X^1,\Phi^0)$ and are mapped to the relevant identity transformation by~$\Cat(\X^1,\Psi^0)$. These facts are verified by direct calculation, using~$\Phi^0 \cdot \overline{\lambda^0} = \lambda^0$ and~$\Psi^0 \cdot \overline{\lambda^0} = 1_{\Psi^0\circ \Theta^0}$.
    
    Next, we check external functoriality of~$(\overline{\Lambda^0}, \overline{\Lambda^1})$ and~$(\overline{\lambda_0},\overline{\lambda_1})$ simultaneously. We are required to show that
    \begin{align}\label{comp_eq}
        \odot \cdot (\overline{\lambda^1} \times_{\overline{\lambda^0}} \overline{\lambda^1}) = \overline{\lambda^1} \cdot \odot
    \end{align}
    as morphisms in~$\Cat(\X^1 \times_{\X_0} \X^1, \K^1)$, and that
    \begin{align}\label{id_eq}
        \I^\K \cdot \overline{\lambda^0} = \overline{\lambda^1} \cdot \I^\X
    \end{align}
    as morphisms in~$\Cat(\X^0,\K^1)$.

    Again, we know that the codomains are equal, so it is enough to show that each side of (\ref{comp_eq}) has the same image under~$\Cat(\X^1 \times_{\X^0} \X^1, \Phi^1)$ and is sent to the identity by~$\Cat(\X^1 \times_{\X^0} \X^1, \Psi^1)$, and that each side of (\ref{id_eq}) has the same image under~$\Cat(\X^0,\Phi^1)$ and is sent to the identity by~$\Cat(\X^0,\Psi^1)$. These facts are again verified by direct calculation.

    Finally, we check the compatibility of~$\overline{\Lambda^1}$ with the associators and unitors. We are required to show that
    \begin{align}\label{alpha_eq}
        \overline{\Lambda^1} \cdot \assoc^\X = \assoc^\K \cdot (\overline{\Lambda^1} \times_{\overline{\Lambda^0}} \overline{\Lambda^1} \times_{\overline{\Lambda^0}} \overline{\Lambda^1})
    \end{align}
    as morphisms in~$\Cat(\X^1 \times_{\X^0} \X^1 \times_{\X^0} \X^1, \K^1)$, that
    \begin{align}\label{rho_eq}
        \overline{\Lambda^1}\cdot \unitR^\X = \unitR^\K \cdot \overline{\Lambda^1}\,,
    \end{align}
    and that
    \begin{align}\label{lambda_eq}
        \overline{\Lambda^1} \cdot \unitL^\X = \unitL^\K \cdot \overline{\Lambda^1}
    \end{align}
    as morphisms in~$\Cat(\X^1,\K^1)$.

    In each of (\ref{alpha_eq}), (\ref{rho_eq}), and (\ref{lambda_eq}), it is straightforward that the domain and codomain functors of the transformations are equal. It therefore suffices to check that the left and right sides of (\ref{alpha_eq}) have equal images under~$\Cat(\X^1 \times_{\X^0} \X^1 \times_{\X^0} \X^1, \Phi^1)$ and~$\Cat(\X^1 \times_{\X^0} \X^1 \times_{\X^0} \X^1, \Psi^1)$, that the left and right sides of (\ref{rho_eq}) have equal images under~$\Cat(\X^1,\Phi^1)$ and~$\Cat(\X^1,\Psi^1)$, and that the left and right sides of (\ref{lambda_eq}) have equal images under~$\Cat(\X^1,\Phi^1)$ and~$\Cat(\X^1,\Psi^1)$. This is because condition~\ref{compat} of Definition~\ref{def:TSDF} ensures that a morphism \emph{with a given signature} in the apex of a two-sided discrete fibration is determined by its two images. Each equality of images is verified by direct calculation, using~$\Phi^1 \circ \overline{\Lambda^1} = \Lambda^1$ and~$\Psi^1 \circ \overline{\Lambda^1} = \Psi^1\circ\Theta^1$ together with the compatibility of~$\Lambda^1$ and~$\Theta^1$ themselves with associators and unitors.
    
    Lifts over~$\Psi$ are constructed analogously, and condition~\ref{compat} of Definition~\ref{def:TSDF} is immediate from the component-wise nature of the construction.
\end{proof}
We will stick with this easier component-wise characterisation for the remainder of the paper.
\begin{corollary}\label{cor:TSDCoE_is_TSDDF}
    For any lax double functor~$\Omega : \A^{\op} \times \B \to \SSpan$, the two-sided double category of elements~$\A \xleftarrow{\pi_{\A}} \TSDCoE(\Omega) \xrightarrow{\pi_{\B}} \B$ is a two-sided discrete double fibration.
\end{corollary}
\begin{proof}
    By construction,
    \[\begin{tikzcd}[ampersand replacement=\&]
    	\&\& {(\TSDCoE(\Omega))^0} \&\& \\
    	{\A^0} \&\&\&\& {\B^0} \\
    	\&\& {\TSCoE(\Omega^0)}
    	\arrow["{(\pi_\A)^0}"', from=1-3, to=2-1]
    	\arrow["{(\pi_\B)^0}", from=1-3, to=2-5]
    	\arrow[between={0.2}{0.8}, no head, from=1-3, to=3-3]
    	\arrow[shift right, between={0.2}{0.8}, no head, from=1-3, to=3-3]
    	\arrow["{\pi_{\A^0}}", from=3-3, to=2-1]
    	\arrow["{\pi_{\B^0}}"', from=3-3, to=2-5]
    \end{tikzcd}\,,\]
    and
    \[\begin{tikzcd}[ampersand replacement=\&]
    	\&\& {(\TSDCoE(\Omega))^1} \&\& \\
    	{\A^1} \&\&\&\& {\B^1} \\
    	\&\& {\TSCoE(\apex \circ \Omega^1)}
    	\arrow["{(\pi_\A)^1}"', from=1-3, to=2-1]
    	\arrow["{(\pi_\B)^1}", from=1-3, to=2-5]
    	\arrow[shift right, between={0.2}{0.8}, no head, from=1-3, to=3-3]
    	\arrow[between={0.2}{0.8}, no head, from=1-3, to=3-3]
    	\arrow["{\pi_{\A^1}}", from=3-3, to=2-1]
    	\arrow["{\pi_{\B^1}}"', from=3-3, to=2-5]
    \end{tikzcd}\,,\]
    which are TSDFs according to Proposition~\ref{prop:TSCoE_is_TSDF}.
\end{proof}

\subsection{A quasi-inverse to the two-sided category of elements}
In this final section, we construct a quasi-inverse for the two-sided category of elements construction, inspired heavily by the construction of Lambert~\cite[Section 2.3]{Lambert} in the one-sided case. 
\begin{proposition}\label{prop:right_to_left_obj}
    Let~$\A \xleftarrow{\Phi} \K \xrightarrow{\Psi} \B$ be a two-sided discrete double fibration. There is a lax double functor 
    \[[\Phi,\Psi] = ([\Phi,\Psi]^0, [\Phi,\Psi]^1, \mu,\nu) : \A^{\op} \times \B \to \SSpan\] 
    determined by:
    \begin{enumerate}[(i)]
        \item~$[\Phi,\Psi]^0 = [\Phi^0,\Psi^0]$;\label{i}
        \item~$\apex \circ [\Phi,\Psi]^1 = [\Phi^1,\Psi^1]$;\label{ii}
        \item the left and right legs of~$[\Phi,\Psi]^1(p,q)$ are restrictions of~$\src$ and~$\tgt$ respectively;\label{iii}
        \item the apex maps of the laxity cells~$\mu$ are restrictions of~$\odot^\K$; and\label{v}
        \item the apex maps of the unity cells~$\nu$ are restrictions of~$\I^\K$.\label{iv}
    \end{enumerate}
\end{proposition}
\begin{proof}
    Let
    \[\begin{tikzcd}[ampersand replacement=\&]
    	A \& C \\
    	{A'} \& {C'}
    	\arrow[""{name=0, anchor=center, inner sep=0}, "P"{inner sep=.8ex}, "\shortmid"{marking}, from=1-1, to=1-2]
    	\arrow["a", from=2-1, to=1-1]
    	\arrow[""{name=1, anchor=center, inner sep=0}, "{P'}"'{inner sep=.8ex}, "\shortmid"{marking}, from=2-1, to=2-2]
    	\arrow["c"', from=2-2, to=1-2]
    	\arrow["p"', between={0.2}{0.8}, Rightarrow, nfold, from=1, to=0]
    \end{tikzcd}
    \quad\text{and}\quad
    \begin{tikzcd}[ampersand replacement=\&]
    	B \& D \\
    	{B'} \& {D'}
    	\arrow[""{name=0, anchor=center, inner sep=0}, "Q"{inner sep=.8ex}, "\shortmid"{marking}, from=1-1, to=1-2]
    	\arrow["b"', from=1-1, to=2-1]
    	\arrow["d", from=1-2, to=2-2]
    	\arrow[""{name=1, anchor=center, inner sep=0}, "{Q'}"'{inner sep=.8ex}, "\shortmid"{marking}, from=2-1, to=2-2]
    	\arrow["q", between={0.2}{0.8}, Rightarrow, nfold, from=0, to=1]
    \end{tikzcd}
    \]
    be cells in~$\A$ and~$\B$ respectively.
    
   ~$[\Phi,\Psi]^1$ is determined by~\ref{ii}, and~\ref{iii}. Indeed, compatibility of~$\Phi$ and~$\Psi$ with exterior domain and codomain functors implies that the spans in the diagram
    \[\begin{tikzcd}[ampersand replacement=\&]
    	{[\Phi^0,\Psi^0](A,B)} \& {[\Phi^1,\Psi^1](P,Q)} \& {[\Phi^0,\Psi^0](C,D)} \\
    	{[\Phi^0,\Psi^0](A',B')} \& {[\Phi^1,\Psi^1](P',Q')} \& {[\Phi^0,\Psi^0](C',D')}
    	\arrow["{[\Phi^0,\Psi^0](a,b)}"', from=1-1, to=2-1]
    	\arrow["\src"', from=1-2, to=1-1]
    	\arrow["\tgt", from=1-2, to=1-3]
    	\arrow["{[\Phi^1,\Psi^1](p,q)}", from=1-2, to=2-2]
    	\arrow["{[\Phi^0,\Psi^0](c,d)}", from=1-3, to=2-3]
    	\arrow["\src", from=2-2, to=2-1]
    	\arrow["\tgt"', from=2-2, to=2-3]
    \end{tikzcd}\]
    are well-defined. To show that the diagram commutes, it will be enough to show that the two diagrams
    \[\begin{tikzcd}[ampersand replacement=\&]
    	{[\Phi^0,\Psi^0](A,B)} \& {[\Phi^1,\Psi^1](P,Q)} \& {[\Phi^0,\Psi^0](C,D)} \\
    	{[\Phi^0,\Psi^0](A',B)} \& {[\Phi^1,\Psi^1](P',Q)} \& {[\Phi^0,\Psi^0](C',D)}
    	\arrow["{[\Phi^0,\Psi^0](a,1_B)}"', from=1-1, to=2-1]
    	\arrow["\src"', from=1-2, to=1-1]
    	\arrow["\tgt", from=1-2, to=1-3]
    	\arrow["{[\Phi^1,\Psi^1](p,1_Q)}", from=1-2, to=2-2]
    	\arrow["{[\Phi^0,\Psi^0](c,1_D)}", from=1-3, to=2-3]
    	\arrow["\src", from=2-2, to=2-1]
    	\arrow["\tgt"', from=2-2, to=2-3]
    \end{tikzcd}\]
    and
    \[\begin{tikzcd}[ampersand replacement=\&]
    	{[\Phi^0,\Psi^0](A,B)} \& {[\Phi^1,\Psi^1](P,Q)} \& {[\Phi^0,\Psi^0](C,D)} \\
    	{[\Phi^0,\Psi^0](A,B')} \& {[\Phi^1,\Psi^1](P,Q')} \& {[\Phi^0,\Psi^0](C,D')}
    	\arrow["{[\Phi^0,\Psi^0](1_A,b)}"', from=1-1, to=2-1]
    	\arrow["\src"', from=1-2, to=1-1]
    	\arrow["\tgt", from=1-2, to=1-3]
    	\arrow["{[\Phi^1,\Psi^1](1_P,q)}", from=1-2, to=2-2]
    	\arrow["{[\Phi^0,\Psi^0](1_C,d)}", from=1-3, to=2-3]
    	\arrow["\src", from=2-2, to=2-1]
    	\arrow["\tgt"', from=2-2, to=2-3]
    \end{tikzcd}\]
    commute. We will focus on the left hand square of the first diagram; the other squares are analogous. Let~$K \in [\Phi^1,\Psi^1](P,Q)$ and denote by~$\overline p$ the unique morphism of~$\K^1$ with interior codomain~$K$ such that~$\Phi^1 \overline p = p$ and~$\Psi^1 \overline p = 1_{\Psi^1(K)}$. The lower path of the square maps~$K$ to the interior domain of~$\src (\overline p)$. On the other hand, denote by~$\overline a$ the unique morphism of~$\K^0$ with interior codomain~$\src (K)$ such that~$\Phi^0 (\overline a) = a$ and~$\Psi^0 (\overline a) = 1_{\Psi^0 \src (K)}$. The higher path of the square maps~$K$ to the domain of~$\overline a$. But 
    \[\Phi^0 \circ \src (\overline p) = \src \circ \Phi^1 (\overline p) = \src (p) = a\] and 
    \[\Psi^0 \circ \src (\overline p) = \src \circ \Psi^1 (\overline p) = \src (1_{\Psi^1 (K)}) = 1_{\Psi^0 \circ \src (K)}\,,\]
    so by uniqueness~$\src (\overline p) = \overline a$ and in particular their domains are equal.

    The unity cells are determined by~\ref{iv}. Indeed, strict double functoriality of~$\Phi$ and~$\Psi$ means that the map 
    \[K \mapsto \I^\K K : [\Phi_0,\Psi_0](A,B) \to [\Phi_1,\Psi_1](\I A,\I B)\] 
    is well defined, and the diagram
    \[\begin{tikzcd}[ampersand replacement=\&]
    	{[\Phi^0,\Psi^0](A,B)} \& {[\Phi^0,\Psi^0](A,B)} \& {[\Phi^0,\Psi^0](A,B)} \\
    	{[\Phi^0,\Psi^0](A,B)} \& {[\Phi^1,\Psi^1](\I A,\I B)} \& {[\Phi^0,\Psi^0](A,B)}
    	\arrow[no head, from=1-1, to=2-1]
    	\arrow[shift left, no head, from=1-1, to=2-1]
    	\arrow[no head, from=1-2, to=1-1]
    	\arrow[shift left, no head, from=1-2, to=1-1]
    	\arrow[no head, from=1-2, to=1-3]
    	\arrow[shift right, no head, from=1-2, to=1-3]
    	\arrow["{\I^\K}", from=1-2, to=2-2]
    	\arrow[no head, from=1-3, to=2-3]
    	\arrow[shift left, no head, from=1-3, to=2-3]
    	\arrow["\src", from=2-2, to=2-1]
    	\arrow["\tgt"', from=2-2, to=2-3]
    \end{tikzcd}\]
    clearly commutes. For naturality, it is required that the squares
    \[\begin{tikzcd}[ampersand replacement=\&]
    	{[\Phi^0,\Psi^0](A,B)} \& {[\Phi^1,\Psi^1](\I A,\I B)} \\
    	{[\Phi^0,\Psi^0](A',B)} \& {[\Phi^1,\Psi^1](\I A', \I B)}
    	\arrow["{\I^\K}", from=1-1, to=1-2]
    	\arrow["{[\Phi^0,\Psi^0](a,1_B)}"', from=1-1, to=2-1]
    	\arrow["{[\Phi^1,\Psi^1](\I a, 1_{\I B})}", from=1-2, to=2-2]
    	\arrow["{\I^\K}"', from=2-1, to=2-2]
    \end{tikzcd}\]
    and
    \[
    \begin{tikzcd}[ampersand replacement=\&]
    	{[\Phi^0,\Psi^0](A,B)} \& {[\Phi^1,\Psi^1](\I A,\I B)} \\
    	{[\Phi^0,\Psi^0](A,B')} \& {[\Phi^1,\Psi^1](\I A, \I B')}
    	\arrow["{\I^\K}", from=1-1, to=1-2]
    	\arrow["{[\Phi^0,\Psi^0](1_A,b)}"', from=1-1, to=2-1]
    	\arrow["{[\Phi^1,\Psi^1](1_{\I A}, \I b)}", from=1-2, to=2-2]
    	\arrow["{\I^\K}"', from=2-1, to=2-2]
    \end{tikzcd}
    \]
    commute. We will focus on the left hand square; the right hand square is analogous. Let~$K \in [\Phi^0,\Psi^0](A,B)$ and denote by~$\overline a$ the unique morphism of~$\K^0$ with codomain~$K$ such that~$\Phi^0(\overline a) = a$ and~$\Psi^0(\overline a) = 1_{\Psi^0(K)}$. The lower path of the square sends~$K$ to the domain of~$\I^\K \overline a$. On the other hand, denote by~$\overline{\I a}$ the unique morphism of~$\K^1$ with interior codomain~$\I^\K K$ such that~$\Phi^1(\overline{\I a}) = \I a$ and~$\Psi^1(\overline{\I a}) = 1_{\Psi^1(\I^\K K)}$. The higher path of the square sends~$K$ to the domain of~$\overline{\I a}$. But 
    \[\Phi^1(\I^\K \overline a) = \I \circ \Phi^0 (\overline a) = \I a\] 
    and 
    \[\Psi^1(\I^\K \overline a) = \I \circ \Psi^0 (\overline a) = \I 1_{\Psi^0(K)} = 1_{\Psi^1(\I^\K K)}\,,\]
    so by uniqueness~$\I^\K \overline a = \overline{\I a}$ and in particular their domains are equal.

    The laxity cells are determined by~\ref{v}. Indeed, let
    \[\begin{tikzcd}[ampersand replacement=\&]
    	A \& C \& E \\
    	{A'} \& {C'} \& {E'}
    	\arrow[""{name=0, anchor=center, inner sep=0}, "P"{inner sep=.8ex}, "\shortmid"{marking}, from=1-1, to=1-2]
    	\arrow[""{name=1, anchor=center, inner sep=0}, "R"{inner sep=.8ex}, "\shortmid"{marking}, from=1-2, to=1-3]
    	\arrow["a", from=2-1, to=1-1]
    	\arrow[""{name=2, anchor=center, inner sep=0}, "{P'}"'{inner sep=.8ex}, "\shortmid"{marking}, from=2-1, to=2-2]
    	\arrow["c"', from=2-2, to=1-2]
    	\arrow[""{name=3, anchor=center, inner sep=0}, "{R'}"'{inner sep=.8ex}, "\shortmid"{marking}, from=2-2, to=2-3]
    	\arrow["e"', from=2-3, to=1-3]
    	\arrow["p"', between={0.2}{0.8}, Rightarrow, nfold, from=2, to=0]
    	\arrow["r"', between={0.2}{0.8}, Rightarrow, nfold, from=3, to=1]
    \end{tikzcd}
    \quad \text{and} \quad
    \begin{tikzcd}[ampersand replacement=\&]
    	B \& D \& F \\
    	{B'} \& {D'} \& {F'}
    	\arrow[""{name=0, anchor=center, inner sep=0}, "Q"{inner sep=.8ex}, "\shortmid"{marking}, from=1-1, to=1-2]
    	\arrow["b"', from=1-1, to=2-1]
    	\arrow[""{name=1, anchor=center, inner sep=0}, "S"{inner sep=.8ex}, "\shortmid"{marking}, from=1-2, to=1-3]
    	\arrow["d", from=1-2, to=2-2]
    	\arrow["f", from=1-3, to=2-3]
    	\arrow[""{name=2, anchor=center, inner sep=0}, "{Q'}"'{inner sep=.8ex}, "\shortmid"{marking}, from=2-1, to=2-2]
    	\arrow[""{name=3, anchor=center, inner sep=0}, "{S'}"', from=2-2, to=2-3]
    	\arrow["q", between={0.2}{0.8}, Rightarrow, nfold, from=0, to=2]
    	\arrow["s", between={0.2}{0.8}, Rightarrow, nfold, from=1, to=3]
    \end{tikzcd}\]
    be composable cells in~$\A$ and~$\B$ respectively. Strict double functoriality of~$\Phi$ and~$\Psi$ implies that the map 
    \[(U,V) \mapsto U \odot^\K V : [\Phi^1,\Psi^1](P,Q) \pullback{\src}{\tgt}[\Phi^1,\Psi^1](R,S) \mapsto [\Phi^1,\Psi^1](P \odot R, Q \odot S)\] 
    is well defined, and the diagram
    \[\begin{tikzcd}[ampersand replacement=\&]
    	{[\Phi^0,\Psi^0](A,B)} \& {[\Phi^1,\Psi^1](P,Q) \pullback{\src}{\tgt}[\Phi^1,\Psi^1](R,S)} \& {[\Phi^0,\Psi^0](C,D)} \\
    	{[\Phi^0,\Psi^0](A,B)} \& {[\Phi^1,\Psi^1](P \odot R, Q \odot S)} \& {[\Phi^0,\Psi^0](C,D)}
    	\arrow[no head, from=1-1, to=2-1]
    	\arrow[shift left, no head, from=1-1, to=2-1]
    	\arrow["{\src \circ \mathsf{pr}_1}"', from=1-2, to=1-1]
    	\arrow["{\tgt \circ \mathsf{pr}_2}", from=1-2, to=1-3]
    	\arrow["{\odot^\K}", from=1-2, to=2-2]
    	\arrow[no head, from=1-3, to=2-3]
    	\arrow[shift left, no head, from=1-3, to=2-3]
    	\arrow["\src", from=2-2, to=2-1]
    	\arrow["\tgt"', from=2-2, to=2-3]
    \end{tikzcd}\]
    clearly commutes. For naturality, it is required that the diagrams
    \[\begin{tikzcd}[ampersand replacement=\&]
    	{[\Phi^1,\Psi^1](P,Q)\pullback{\src}{\tgt}[\Phi^1,\Psi^1](R,S)} \&\& {[\Phi^1,\Psi^1](P \odot R,Q \odot S)} \\
    	\\
    	{[\Phi^1,\Psi^1](P',Q)\pullback{\src}{\tgt}[\Phi^1,\Psi^1](R',S)} \&\& {[\Phi^1,\Psi^1](P' \odot R', Q \odot S)}
    	\arrow["{\odot^\K}", from=1-1, to=1-3]
    	\arrow["{[\Phi^1,\Psi^1](p,1_Q) \pullback{\src}{\tgt}[\Phi^1,\Psi^1](r,1_{S})}"', from=1-1, to=3-1]
    	\arrow["{[\Phi^1,\Psi^1](p \odot r, 1_{Q \odot S})}", from=1-3, to=3-3]
    	\arrow["{\odot^\K}"', from=3-1, to=3-3]
    \end{tikzcd}
    \]
    and
    \[\begin{tikzcd}[ampersand replacement=\&]
    	{[\Phi^1,\Psi^1](P,Q)\pullback{\src}{\tgt}[\Phi^1,\Psi^1](R,S)} \&\& {[\Phi^1,\Psi^1](P \odot R, Q\odot S)} \\
    	\\
    	{[\Phi^1,\Psi^1](P,Q')\pullback{\src}{\tgt}[\Phi^1,\Psi^1](R,S')} \&\& {[\Phi^1,\Psi^1](P \odot R, Q' \odot S')}
    	\arrow["{\odot^\K}", from=1-1, to=1-3]
    	\arrow["{[\Phi^1,\Psi^1](1_{P},q) \pullback{\src}{\tgt}[\Phi^1,\Psi^1](1_R,s)}"', from=1-1, to=3-1]
    	\arrow["{[\Phi^1,\Psi^1](1_{P \odot R}, q \odot s)}", from=1-3, to=3-3]
    	\arrow["{\odot^\K}"', from=3-1, to=3-3]
    \end{tikzcd}\]
    commute. We will focus on the first square; the second square is analogous. 
    
    Let~$(U,V) \in [\Phi^1,\Psi^1](P,Q)\pullback{\src}{\tgt}[\Phi^1,\Psi^1](R,S)$, denote by~$\overline{p}$ the unique morphism in~$\K^1$ with interior codomain~$U$ mapped to~$p$ by~$\Phi^1$ and to~$1_{\Psi^1(U)}$ by~$\Psi^1$, and denote by~$\overline r$ the unique morphism in~$\K^1$ with interior codomain~$V$ mapped to~$r$ by~$\Phi^1$ and to~$1_{\Psi^1(V)}$ by~$\Psi^1$. The lower path of the square sends~$(U,V)$ to the interior domain of~$\overline p \odot^\K \overline r$. On the other hand, denote by~$\overline{p \odot r}$ the unique morphism in~$\K^1$ with interior codomain~$U \odot^\K V$ mapped to~$p \odot r$ by~$\Phi^1$ and to~$1_{\Psi^1(U \odot^\K V)}$ by~$\Psi^1$. The higher path of the square sends~$(U,V)$ to the interior domain of~$\overline{p \odot r}$. But 
    \[\Phi^1(\overline p \odot^\K \overline r) = \Phi^1(\overline p) \odot \Phi^1(\overline r) = p \odot r\]
    and
    \[\Psi^1(\overline p \odot^\K \overline r) = \Psi^1(\overline p) \odot \Psi^1(\overline r) = 1_{\Psi^1(U)} \odot 1_{\Psi^1(V)} = 1_{\Psi^1(U \odot^\K V)}\,,\]
    so by uniqueness~$\overline p \odot^\K \overline r = \overline{p \odot r}$, and in particular their interior domains are equal.

    It remains to check associativity for~$\mu$ and unitivity for~$\nu$. Associativity for~$\mu$ unpacks to the statement: for externally composable proarrows 
    \[\bullet \xproarrow{U} \bullet \xproarrow{V} \bullet \xproarrow{W} \bullet\]
    in~$\K$, writing~$a$ for the appropriate component of~$\assoc^{\A^{\op}\times \B}$, we have
    \[[\Phi^1,\Psi^1](a) : U \odot (V \odot W) \mapsto (U \odot V) \odot W\,.\]
    This follows from Lemma~\ref{lem:transport}; since~$\Phi$ and~$\Psi$ are strict,~$\assoc^\K$ lives over
    \[\assoc^{\A^{\op}\times \B} = ((\assoc^\A)^{-1},\assoc^\B)).\] 
    Left unitivity for~$\nu$ unpacks to the statement: for a proarrow~$U : K \proarrow L$ in~$\K$, writing~$l$ for the appropriate component of~$\unitL^{\A^{\op}\times \B}$, we have
    \[[\Phi^1,\Psi^1](l) : \I^{\K}(K) \odot U \mapsto U\,.\]
    This also follows from Lemma~\ref{lem:transport}; since~$\Phi$ and~$\Psi$ are strict,~$\unitL^\K$ lives over 
    \[\unitL^{\A^{\op}\times \B} =((\unitL^\A)^{-1},\unitL^\B)\,.\] 
    Right unitivity is analogous.
    \end{proof}

\begin{proposition}\label{prop:right_to_left_morph}
    Given a morphism
    \[\begin{tikzcd}[ampersand replacement=\&]
    	\&\& \K \&\& \\
    	\A \&\&\&\& \B \\
    	\&\& {\K'}
    	\arrow["\Phi"', from=1-3, to=2-1]
    	\arrow["\Psi", from=1-3, to=2-5]
    	\arrow["\Theta"{description}, from=1-3, to=3-3]
    	\arrow["{\Phi'}", from=3-3, to=2-1]
    	\arrow["{\Psi'}"', from=3-3, to=2-5]
    \end{tikzcd}\]
    of two-sided discrete double fibrations, there is a double transformation~$[\Theta] : [\Phi,\Psi] \Rightarrow [\Phi',\Psi']$ determined by:
    \begin{enumerate}[(i)]
        \item~$[\Theta]^0 = [\Theta^0]$; and
        \item~$\apex \cdot [\Theta]^1 = [\Theta^1]$.\label{[T]ii}
    \end{enumerate}
\end{proposition}
\begin{proof}
   ~$[\Theta]^1$ is determined by~\ref{[T]ii}. Indeed, the diagram
    \[\begin{tikzcd}
    	{[\Phi^0,\Psi^0](A,B)} && {[\Phi^1,\Psi^1](P,Q)} && {[\Phi^0,\Psi^0](C,D)} \\
    	\\
    	{[(\Phi')^0,(\Psi')^0](A,B)} && {[(\Phi')^1,(\Psi')^1](P,Q)} && {[(\Phi')^0,(\Psi')^0](C,D)}
    	\arrow["{[\Theta^0]_{(A,B)}}", from=1-1, to=3-1]
    	\arrow["\src"', from=1-3, to=1-1]
    	\arrow["\tgt", from=1-3, to=1-5]
    	\arrow["{[\Theta^1]_{(P,Q)}}", from=1-3, to=3-3]
    	\arrow["{[\Theta^0]_{(A,B)}}", from=1-5, to=3-5]
    	\arrow["\src", from=3-3, to=3-1]
    	\arrow["\tgt"', from=3-3, to=3-5]
    \end{tikzcd}\]
    commutes. External functoriality follows immediately from the strict external functoriality of~$\Theta$. 
\end{proof}
We are now ready to state and prove a representation theorem for two-sided discrete double fibrations.
\begin{theorem}\label{thm:rep2}
    For all double categories~$\A$ and~$\B$, there is an equivalence of categories
    \[\Dbl_{\text{lax}}(\A^{\op} \times \B, \SSpan) \simeq \TSDDFib(\A,\B)\]
    whose left-to-right component is~$\TSDCoE$ and whose right-to-left component is~$[\blank]$, as in Propositions~\ref{prop:right_to_left_obj} and~\ref{prop:right_to_left_morph}.
\end{theorem}
\begin{proof}
    We define a natural isomorphism~$\eta : 1_{\Dbl_{\text{lax}}(\A^{\op} \times \B, \SSpan)} \cong [\blank] \circ \TSDCoE$ using the construction~$\eta$ in the proof of Theorem~\ref{thm:rep1}. Its component at~$\Omega$ will be the double transformation~$\eta_\Omega : \Omega \implies [\pi_{\A},\pi_{\B}]$ determined by
    \begin{align*}
        (\eta_\Omega)^0 &= \eta_{\Omega^0} : \Omega^0 \implies [\pi_{\A^0}, \pi_{\B^0}] = [\pi_\A, \pi_\B]^0 \\
        \apex \cdot (\eta_\Omega)^1 &= \eta_{\apex \circ \Omega^1} : \apex \circ \Omega^1 \implies [\pi_{\A^1},\pi_{\B^1}] = \apex \circ [\pi_{\A}, \pi_{\B}]^1\,.
    \end{align*}
    Functoriality for~$\eta_\Omega$ is trivial, since the action of the laxity cells in~$[\pi_{\A},\pi_{\B}]$ is exactly the action of the laxity cells of~$\Omega$.

    We define a natural isomorphism~$\epsilon : 1_{\TSDDFib(\A,\B)} \cong \TSDCoE \circ [\blank]$ using the construction~$\epsilon$ in the proof of Theorem~\ref{thm:rep1}. Its component at~$\A \xleftarrow{\Phi} \K \xrightarrow{\Psi} \B$ is the strict double functor~$\epsilon_{\Phi,\Psi} : \K \to \TSDCoE([\Phi,\Psi])$ given by
    \begin{align*}
        &(\epsilon_{\Phi,\Psi})^0 = \epsilon_{\Phi^0,\Psi^0} : \K^0 \to \TSCoE([\Phi^0,\Psi^0]) \quad = (\TSDCoE([\Phi,\Psi]))^0 \\
        &(\epsilon_{\Phi,\Psi})^1 = \epsilon_{\Phi^1,\Psi^1} : \K^1 \to \TSCoE([\Phi^1,\Psi^1]) \quad = (\TSDCoE([\Phi,\Psi]))^1\,.
    \end{align*}
    Strict functoriality is immediate from strict functoriality of~$\Phi$ and~$\Psi$.
\end{proof}

\section{Summary and Discussion of future work}
We have described the \emph{two-sided double category of elements} associated with a lax double functor~$\A^{\op} \times \B \to \SSpan$. When~$\A = \B$, we have also described the \emph{diagonal double subcategory} of the two-sided double category of elements, which is the object component of a functor~$\DDiag$. By taking the base~$\A$ to be a certain double category whose proarrows are cospans, we have shown in two examples that~$\DDiag$ has applications to the theory of open systems. To give theoretical closure to the paper, we have appropriately defined \emph{two-sided discrete double fibrations}, and we have proved a corresponding representation theorem that characterises two-sided discrete double fibrations as two-sided double categories of elements.

Notably, we have not yet shown an example of a double functor between two double categories of open systems constructed via~$\DDiag$. We hope to explore this possibility in future work, although it is important to note that not every double functor between such double categories that is compatible with the projections to~$\A$ will arise in this way; while~$\TSDCoE$ is part of the equivalence in Theorem~\ref{thm:rep2}, we do not have such a result for~$\DDiag$. Indeed, a double functor~$\DDiag(\Omega) \to \DDiag(\Gamma)$ will only arise in this way if the appropriate maps~$\Omega(X,X) \to \Gamma(X,X)$ for a proarrow~$X$ in~$\A$ and~$\Omega(A,A) \to \Gamma(A,A)$ for an object~$A$ in~$\A$ happen to be the diagonal components of a natural family of maps~$\Omega(X_1,X_2) \to \Gamma(X_1,X_2)$ and~$\Omega(A_1,A_2) \to \Gamma(A_1,A_2)$, respectively. For example, the \emph{black boxing} double functor of Baez and Courser is defined with reference to the steady state of a Markov process, which is only meaningful when~$X_1 = X_2$, so we do not expect to recover it using~$\DDiag$.

Another aspect that we look forward to is the use of the full double-categorical structure available in~$\CCospan$ and~$\SSpan$ when it comes to applications. Both of our examples start with lax double functors that have trivial object/arrow components, and both have proarrow/cell components that depend only on the apex of the cospan. As illustrated by Patterson~\cite[Section 3]{Patt} in the one-sided case, a non-trivial object/arrow component means that the feet of each decorated cospan are also decorated, that these decorations are determined by the decoration of the apex, and that composition is defined only when the decorations of the appropriate feet match. In short, the object/arrow component of the input lax double functor can be used to specify an extra compatibility between open systems that is required before they can be composed in the output double category. In the future, we hope to exhibit examples that use this available structure in the two-sided case.

Finally, just as the Grothendieck construction generalises the category of elements construction, the two-sided Grothendieck construction generalises the two-sided category of elements construction. The two-sided Grothendieck construction takes as input a (pseudo) functor 
\[\Omega : \Acal^{\op} \times \Bcal \to \Cat\]
and outputs a category whose objects are triples~$(A,K,B)$ with~$A$ an object of~$\Acal$,~$B$ an object of~$\Bcal$, and~$K$ an object of~$\Omega(A,B)$. A morphism~$(A,K,B) \to (A',K',B')$ is a triple~$(a, k, b)$ where~$a : A \to A'$ is a morphism of~$\Acal$,~$b : B \to B'$ is a morphism of~$\Bcal$, and~$k : \Omega(a,1_{B'})(K') \to \Omega(1_{A},b)(K)$ is a morphism of~$\Omega(A,B')$. In fact, there is a choice to be made about the direction of~$k$; we can define a similar category where~$k : \Omega(1_{A},b)(K) \to \Omega(a,1_{B'})(K')$. 

Consider, for example, the functor~$\Rel(\blank,\blank) : \Set^{\op} \times \Set \to \Cat$ defined as in Example~\ref{ex:TSCoE} except that the hom-set~$\Rel(A_1,A_2)$ becomes a poset by $r \leq s$ if and only if $a \to_r b$ implies $a \to_s b$. An object of either two-sided Grothendieck construction is a relation, and an object of its diagonal subcategory is a directed graph. But now, depending on the directional convention, a morphism of the diagonal subcategory is a map~$f : A \to A'$ such that either:
\begin{itemize}
    \item~$v \to u$ in~$A$ implies~$f(v) \to f(u)$ in~$A'$ (i.e.~$f$ is a standard graph homomorphism), or
    \item~$f(v) \to u'$ in~$A'$ implies~$v \to u$ for some~$u$ such that~$f(u) = u'$ (i.e.~$f$ reflects edges). 
\end{itemize}
These are the two conditions that together amount to~$f$ being a coalgebra homomorphism, and which by themselves are strictly weaker than~$f$ being a coalgebra homomorphism. We expect that double categories for which proarrows are cospans decorated by directed graphs and for which cells are certain maps of the above kinds would arise as the diagonal subcategories of a \emph{two-sided double Grothendieck construction}.

\printbibliography

\end{document}